\documentclass[10pt]{amsart}

\usepackage{etoolbox}
\patchcmd{\section}{\scshape}{}{}{}

\usepackage[margin=1.5in]{geometry}
\usepackage{amsmath}
\usepackage{amssymb}
\usepackage{amsfonts}
\usepackage{amsthm}
\usepackage{mathtools}
\usepackage{mathrsfs}
\allowdisplaybreaks[1]
\usepackage{enumitem}
\setlist[itemize,1]{label=$\bullet$}

\usepackage[pagebackref=true,colorlinks=true,linkcolor=blue,citecolor=blue,urlcolor=blue]{hyperref}
\usepackage[noabbrev]{cleveref}

\usepackage{aliascnt}
\theoremstyle{plain}
\newtheorem{theorem}{Theorem}[section]
\newaliascnt{lemma}{theorem}
\newtheorem{lemma}[lemma]{Lemma}
\aliascntresetthe{lemma}
\newaliascnt{proposition}{theorem}
\newtheorem{proposition}[proposition]{Proposition}
\aliascntresetthe{proposition}
\newaliascnt{corollary}{theorem}
\newtheorem{corollary}[corollary]{Corollary}
\aliascntresetthe{corollary}
\theoremstyle{definition}
\newaliascnt{definition}{theorem}
\newtheorem{definition}[definition]{Definition}
\aliascntresetthe{definition}
\newaliascnt{example}{theorem}

\aliascntresetthe{example}
\theoremstyle{remark}
\newaliascnt{remark}{theorem}
\newtheorem{remark}[remark]{Remark}
\aliascntresetthe{remark}

\numberwithin{equation}{section}

\newcommand{\Area}{\mathscr A}                 
\newcommand{\hull}{\operatorname{conv}}

\newcommand{\Wn}{\mathcal W}
\newcommand{\Hmin}{\underline H}

\makeatletter
\renewcommand{\paragraph}{\@startsection{paragraph}{4}{0pt}{\medskipamount}{-0.5em}{\bfseries}}
\makeatother

\title[Minkowski inequality for $(n-1)$-convex hypersurfaces]{Minkowski inequality for $(n-1)$-convex hypersurfaces}
\author[Junfang Li]{Junfang Li}
\address{Department of Mathematics, University of Alabama at Birmingham, Birmingham, AL 35294, USA}
\email{jfli@uab.edu}
\author[Xiaolong Li]{Xiaolong Li}
\address{Department of Mathematics and Statistics, Auburn University, Auburn, AL 36849, USA}
\email{xil0005@auburn.edu}
\thanks{The second author was partially supported by NSF-DMS \#2553660 and a start-up grant at Auburn University.}
\date{}

\begin{document}

\begin{abstract}
We prove a sharp Minkowski inequality for smooth closed embedded
$(n-1)$-convex hypersurfaces $\Sigma\subset\mathbb R^{n+1}$
diffeomorphic to $\mathbb S^n$, for every $n\ge2$. We show that
\[
 \Bigl(\int_\Sigma\sigma_{n-1}\,dA\Bigr)^2
 \ge \frac{2n\omega_n}{n-1}\int_\Sigma\sigma_{n-2}\,dA,
\]
with equality if and only if $\Sigma$ is a round sphere.
Here $\sigma_k$ is the $k$-th elementary symmetric function of the
principal curvatures and $\omega_n=|\mathbb S^n|$. We impose no
assumption of star-shapedness, symmetry or outward minimization.
For $n=2$ this gives the classical Minkowski inequality
$\bigl(\int_\Sigma H\,dA\bigr)^2\ge16\pi|\Sigma|$ for every smooth
embedded sphere in $\mathbb R^3$ with positive mean curvature.

We extend Hilbert's spectral argument beyond convex bodies by
constructing a signed support function $\widehat u$ satisfying
$(\Delta_{\mathbb S^n}+n)\widehat u=\nu_\#(\sigma_{n-1}\,dA)$
in the sense of distributions, where $\nu$ is the Gauss map.
By counting the connected components of height superlevel sets
of the enclosed domain, we show that $\widehat u$ dominates the
support function of the convex hull. Minkowski's integral formula
and Hilbert's spectral inequality then give the result.
\end{abstract}


\maketitle

\section{Introduction}\label{sec:introduction}
The Alexandrov--Fenchel inequalities relate the quermassintegrals of
a convex body~\cite{BonnesenFenchel1934,BuragoZalgaller1988,Schneider2014}.
We consider the inequality between the two top nonconstant
quermassintegrals. For a smooth convex body with positive principal curvatures, Hilbert's spectral
argument proves this inequality on the sphere of normal directions.
We show that the argument extends to a class of nonconvex hypersurfaces
by replacing the support function with a signed sum over the fibers
of the Gauss map.

\subsection*{Main result}
Let $\sigma_k$ denote the $k$-th elementary symmetric function of the
principal curvatures with respect to the outward unit normal, with
$\sigma_0=1$. We call a hypersurface $(n-1)$-convex if its principal
curvatures lie in the G\r{a}rding cone $\Gamma_{n-1}$, that is, if
$\sigma_1,\ldots,\sigma_{n-1}>0$.

\begin{theorem}[$(n-1)$-convex spheres]\label{thm:intro-higher}
Let $n\ge2$ and let $\Sigma^n\subset\mathbb R^{n+1}$ be a smooth closed embedded hypersurface diffeomorphic to $\mathbb S^n$ which is $(n-1)$-convex with respect to the outward normal. Then
\[
 \Bigl(\int_\Sigma\sigma_{n-1}\,dA\Bigr)^2\ \ge\ \frac{2n\,\omega_n}{n-1}\int_\Sigma\sigma_{n-2}\,dA ,\qquad \omega_n=|\mathbb S^n|,
\]
with equality if and only if $\Sigma$ is a round sphere.
\end{theorem}

We assume no star-shapedness, symmetry or outward minimization. Earlier sharp results include the cases of
$(n-1)$-convex star-shaped domains~\cite{GuanLi2009},
$(n-1)$-convex spiral-star-shaped domains~\cite{Li2026}, and
axisymmetric hypersurfaces whose sections orthogonal to the axis
are balls~\cite{ShengWang2026}. Chang and Wang~\cite{ChangWang2011}
obtained related inequalities with non-sharp constants under stronger
convexity assumptions.

\subsection*{Mean-convex spheres}
For $n=2$, the condition $\kappa\in\Gamma_1$ is precisely
$H=\kappa_1+\kappa_2>0$. Since $\sigma_0=1$ and $\omega_2=4\pi$,
\Cref{thm:intro-higher} gives the following result.

\begin{corollary}[Mean-convex spheres]\label{thm:intro-spheres}
Let $\Sigma\subset\mathbb R^3$ be a smooth embedded surface diffeomorphic to $\mathbb S^2$ with $H>0$. Then
\[
 \Bigl(\int_\Sigma H\,dA\Bigr)^2\ \ge\ 16\pi|\Sigma| ,
\]
with equality if and only if $\Sigma$ is a round sphere.
\end{corollary}

For a bounded domain $\Omega\subset\mathbb R^3$ with smooth boundary
$\Sigma$ and outward unit normal $\nu$, write
\[
 |\Sigma|:=\text{area of }\Sigma,\qquad \mathscr H:=\int_\Sigma H\,dA .
\]
Minkowski~\cite{Minkowski1903} proved that for every convex body
\begin{equation}\label{eq:mink}
 \mathscr H^2\ \ge\ 16\pi\,|\Sigma| ,
\end{equation}
with equality only for round spheres; in terms of $H_m=\frac12H$ it reads $(\int_\Sigma H_m\,dA)^2\ge4\pi|\Sigma|$. Both sides scale like length squared, and~\eqref{eq:mink} fails for some non-convex surfaces.
It is the case $W_2^2\ge W_1W_3$ of the Alexandrov--Fenchel inequalities for quermassintegrals of convex bodies; see~\cite[Sec.~7.4]{Schneider2014}, \cite{BonnesenFenchel1934,BuragoZalgaller1988}.

\subsection*{The mean-convex problem}
Some curvature condition is necessary, since~\eqref{eq:mink} is false for general surfaces: Dalphin, Henrot, Masnou and Takahashi~\cite[Theorem~1.2]{DHMT} showed that, under an area constraint, $\int_\Sigma H\,dA$ is unbounded below on the class of compact simply connected $C^{1,1}$ surfaces, and Chodosh, Eichmair and Koerber~\cite[Theorem~3]{ChodoshEichmairKoerber2023} constructed smooth axially symmetric spheres, close to the round sphere in $W^{2,p}\cap C^1$ for all $p<\infty$, for which~\eqref{eq:mink} fails. All these surfaces have regions with $H<0$.

One natural condition is \emph{mean convexity}, $H\ge0$. When $H\ge0$, the integral formula gives $2|\Sigma|=\int_\Sigma\langle x,\nu\rangle H\,dA\le\int_\Sigma u_c(\nu)\,H\,dA$, where $u_c$ is the support function of the convex hull of $\Omega$, with equality when $\Sigma$ is convex. Whether~\eqref{eq:mink} holds for all mean-convex surfaces has been asked repeatedly since Trudinger's paper~\cite{Trudinger1994}, whose argument for non-convex domains is incomplete, as observed in~\cite{GuanLi2009} and~\cite[Remark~(4) after Corollary~4.5]{GuanMaTrudingerZhu2010}.
Guan posed it as an open problem~\cite{GuanSciLag,Guan2014} and in a recent survey~\cite{GuanSantalo2026} again listed it as open; it was recorded as open in~\cite{MarsSoria2012} and, more recently, in~\cite[Sec.~1]{Hong2026}, and it is Conjecture~9 of~\cite{ChodoshEichmairKoerber2023}.

\medskip
\noindent\textbf{Known cases.}
\begin{itemize}
\item \emph{Star-shaped surfaces.} Guan and the first author~\cite{GuanLi2009} proved the quermassintegral inequalities, in particular~\eqref{eq:mink}, for mean-convex star-shaped domains; the first author~\cite{Li2026} recently extended this to spiral-star-shaped domains.
\item \emph{Outward-minimizing surfaces.} For outward-minimizing mean-convex surfaces,~\eqref{eq:mink} follows from Huisken's use of the weak inverse mean curvature flow of Huisken and Ilmanen~\cite{HuiskenIlmanen2001} (see~\cite[Theorem~6]{GuanLi2009} and~\cite{HuiskenIAS2009}). Published proofs are given in~\cite[Theorem~2(b)]{FreireSchwartz2014}, for mean-convex outer-minimizing domains, which may be disconnected, and in~\cite{AgostinianiFogagnoloMazzieri2022}.
\item \emph{Axially symmetric surfaces.} Dalphin, Henrot, Masnou and Takahashi proved~\eqref{eq:mink} for axially symmetric genus-zero surfaces whose sections orthogonal to the axis are connected~\cite[Theorem~1.1]{DHMT}; their inequality for $|H|$~\cite[Theorem~1.3]{DHMT} gives it for all axially symmetric genus-zero surfaces with $H\ge0$ (see~\cite[Remark~10]{ChodoshEichmairKoerber2023}).
\end{itemize}

Earlier estimates valid without these geometric assumptions gave
non-sharp constants~\cite{MichaelSimon1973,Castillon2010,Topping2008,Brendle2021,ChangWang2011}.
Our companion paper~\cite{LL-surf} gives a fuller account of the
literature and the connections with general relativity~\cite{Gibbons1997,Mars2009,BrendleWang2014}.

\subsection*{Related work}
In~\cite{LL-surf} we prove the sharp inequality
\[
 \Bigl(\int_\Sigma |H|\,dA\Bigr)^2\ge 16\pi|\Sigma|
\]
for smooth closed embedded surfaces of arbitrary genus in $\mathbb R^3$,
with a remainder term involving the negative part of $H$.
That proof uses a component function and an obstacle problem on the
sphere of normal directions.

Two independent proofs of the inequality for total absolute mean
curvature in $\mathbb R^3$ appeared shortly after the first version
of this paper. Fogagnolo and Mazzieri~\cite{FogagnoloMazzieri2026}
compare a smooth domain with its mean-convex hull and its convex hull.
Luo and Wei~\cite{LuoWei2026} apply Topping's mean-width estimate
directly to the boundary of the strictly outward-minimizing hull.
Both proofs use Topping's integral-geometric work~\cite{Topping2026}.

Here the topology of the sphere allows us to compare the signed
support function directly with the support function of the convex
hull. This comparison holds in every dimension $n\ge2$ and requires
no minimizing hull construction. For $n\ge3$, Minkowski's integral
formula pairs the measure $\nu_\#(\sigma_{n-1}\,dA)$ with the
integral of $\sigma_{n-2}$, which explains the form of
\Cref{thm:intro-higher} (see \Cref{rem:higher-scope}).

\subsection*{Overview of the proof}
We first present the argument in dimension two, where Gauss--Bonnet
gives a direct proof of the topological step. In \Cref{sec:higher}
we use Lefschetz duality to carry out this step in all dimensions.
Let $\mathbb S^2\subset\mathbb R^3$ be the unit sphere, $\Delta$ its Laplacian, $dz$ its area measure and $L=\Delta+2$. The kernel of $L$ consists of the restrictions of linear functions, and for a smooth convex body with positive principal curvatures, $L$ applied to its support function gives the sum of the principal radii of curvature. The Gauss map $\nu:\Sigma\to\mathbb S^2$ pushes $H\,dA$ forward to the \emph{mean area measure} $\mu=\nu_\#(H\,dA)$, which is positive when $H>0$.

\emph{The convex case.} For a smooth convex body with positive principal curvatures and support function $u$, one has $Lu=\mu$. Expanding $u=\sum_ku_k$ in spherical harmonics, with $-\Delta u_k=k(k+1)u_k$, gives $\mathcal E(u)=-\frac12\sum_k\bigl(k(k+1)-2\bigr)\|u_k\|_{L^2}^2$; the term $k=0$ is $\|u_0\|^2_{L^2}=\frac1{4\pi}(\int u\,dz)^2$, the term $k=1$ vanishes and the terms $k\ge2$ are nonpositive. Hence Hilbert's inequality
\[
 \mathcal E(u):=\int_{\mathbb S^2}\Bigl(u^2-\tfrac12|Du|^2\Bigr)\,dz\ \le\ \frac1{4\pi}\Bigl(\int_{\mathbb S^2}u\,dz\Bigr)^2
\]
holds, with equality if and only if $u$ is a constant plus a linear function. Together with $\int u\,d\mu=2\mathcal E(u)$ and $\int u\,dz=\frac12\mathscr H$ it turns Minkowski's formula into~\eqref{eq:mink}:
$2|\Sigma|=\int u\,d\mu=2\mathcal E(u)\le\mathscr H^2/(8\pi)$.

\emph{The non-convex case: the signed support function.} For a non-convex surface the support function $u_c$ of the convex hull need not be a solution of $Lu=\mu$. We replace it by the \emph{signed support function}
\[
 \widehat u(z)=\sum_{x\in\nu^{-1}(z)}\operatorname{sgn}K(x)\,\langle x,z\rangle ,
\]
defined for almost every $z$; it equals $u_c$ when $\Sigma$ is convex. It satisfies $L\widehat u=\mu$ in the sense of distributions, which is a consequence of the area formula for the Gauss map and of the divergence identity of \Cref{sec:preliminaries}. The inequality then follows from
\begin{equation}\label{eq:uhat-uc}
 \widehat u\ \ge\ u_c\qquad\text{on }\mathbb S^2 .
\end{equation}
Indeed, using Minkowski's formula, $\langle x,\nu\rangle\le u_c(\nu)$ and $\mu\ge0$,
\[
 2|\Sigma|=\int_\Sigma\langle x,\nu\rangle H\,dA\le\int u_c\,d\mu\le\int\widehat u\,d\mu=2\mathcal E(\widehat u)\le\frac{\mathscr H^2}{8\pi}.
\]
Two steps need an argument. The last two relations require that $\widehat u$ be regular enough for $\int\widehat u\,d\mu=2\mathcal E(\widehat u)$ to make sense, which is not clear because $\mu$ is only a measure. This is where $H>0$ enters the analysis: it gives $\kappa_1\ge\frac12H>0$, from which $\mu(B_r)\le Cr$ on geodesic balls of $\mathbb S^2$, and the potential theory of $L$ for the measure $\mu$ shows that $\widehat u$ is continuous and in $H^1$, that $\int\widehat u\,d\mu=2\mathcal E(\widehat u)$, and that Hilbert's inequality applies (\Cref{sec:general}, in particular \Cref{lem:linear-growth,lem:regularity,lem:E-inequality}).

\emph{The comparison~\eqref{eq:uhat-uc} and the number of components.} This is the heart of the matter. We sweep $\Omega$ by planes orthogonal to a generic direction $z$ and follow the superlevel sets $F_t=\overline\Omega\cap\{\langle x,z\rangle\ge t\}$ as $t$ decreases. By boundary Morse theory in the sense of Hajduk, $F_t$ changes homotopy type only at heights of points of $\Sigma$ with $\nu=z$. At such a point with $K>0$ a new component is born; at a point with $K<0$ a saddle attaches a one-handle, which either merges two components or closes a loop; and a point with $K>0$ and two negative principal curvatures, which would close a cavity, cannot occur because $H>0$. Choose $T_0<\min_{x\in\overline\Omega}\langle x,z\rangle$. For a sphere the degree of the Gauss map is one by Gauss--Bonnet. Thus there is one more birth than saddle. Since the final domain is connected, every saddle merges two components. Writing each critical height $h$ as $T_0+\int_{T_0}^{u_c(z)}\mathbf 1_{\{t\le h\}}\,dt$ in the signed sum gives
\[
 \widehat u(z)=T_0+\int_{T_0}^{u_c(z)}\beta_0(F_t(z))\,dt .
\]
Here $\beta_0(F_t(z))$ counts the connected components of $F_t(z)$. This count is at least one for every $t\le u_c(z)$, since $F_t\neq\emptyset$ there. Therefore
\[
 \widehat u(z)-u_c(z)=\int_{T_0}^{u_c(z)}\bigl(\beta_0(F_t(z))-1\bigr)\,dt\ \ge\ 0 ,
\]
which is~\eqref{eq:uhat-uc} (\Cref{prop:comparison}). For surfaces of higher genus, loop-closing saddles occur and~\eqref{eq:uhat-uc} can fail, as the circular tori in \Cref{rem:torus} illustrate. Such surfaces require a different argument, which we give in~\cite{LL-surf}.

\emph{Equality.} If equality holds in~\eqref{eq:mink}, then equality holds in Hilbert's inequality, so $\widehat u=c+\langle a,z\rangle$ and $\mu=2c\,dz$; equality in $\widehat u\ge u_c$ then forces $u_c$ to be the support function of a ball $\overline B_c(a)$, and $\langle x-a,\nu\rangle=c$ on $\Sigma$ forces $\Sigma=\partial B_c(a)$.

\medskip
\subsection*{Organization of the paper}
\Cref{sec:preliminaries} fixes the setting and notation and proves a divergence identity for the Gauss map. \Cref{sec:general} develops the potential theory of $L=\Delta+2$ on $\mathbb S^2$ that is needed: the mean area measure and the equation $L\widehat u=\mu$, the linear growth of $\mu$, the regularity of $\widehat u$, and a spectral form of Hilbert's inequality. \Cref{sec:topology} studies the height filtration and proves the formula for $\widehat u$ in terms of the number of components of the superlevel sets. \Cref{sec:spheres} proves the comparison $\widehat u\ge u_c$ for spheres and \Cref{thm:intro-spheres}. \Cref{sec:higher} explains the changes needed in dimension $n$ and proves \Cref{thm:intro-higher}.

\subsection*{AI Disclosure}
ChatGPT and Claude were used as auxiliary tools in preparing this manuscript. The authors take full responsibility for all mathematical arguments.

\section{Preliminaries}
\label{sec:preliminaries}

In this section, we fix the setting and the notation and prove a divergence identity.
Throughout, $\Sigma\subset\mathbb R^3$ is a smooth closed embedded surface. If $\Sigma$ is connected, the Jordan--Brouwer separation theorem shows that $\mathbb R^3\setminus\Sigma$ has exactly one bounded component $\Omega$,
the \emph{interior domain} of $\Sigma$; it is connected, $\partial\Omega=\Sigma$, and $\overline\Omega=\Omega\cup\Sigma$ is compact and connected. The unit normal $\nu$ of $\Sigma$ points out of $\Omega$.
In Sections~2--5, $\Sigma$ is connected and $H>0$ on $\Sigma$ with respect to this normal.
The orientation is not a matter of choice: at a point $p_0$ of $\Sigma$ farthest from the origin both principal curvatures with respect to $\nu=p_0/|p_0|$ are at least $1/|p_0|>0$, so the mean curvature with respect to the opposite normal is negative there.
Hence $H>0$ can only hold for the normal pointing out of $\Omega$. The principal curvatures are $\kappa_1\ge\kappa_2$, $H=\kappa_1+\kappa_2$, $K=\kappa_1\kappa_2$, and a round sphere of radius $r$ has $H=2/r$. Since $\kappa_1+\kappa_2=H>0$,
\begin{equation}\label{eq:kappa1}
 \kappa_1\ge\tfrac12H>0\qquad\text{on }\Sigma ,
\end{equation}
so $\Sigma$ has no point at which the second fundamental form vanishes; points with $K=0$ (where $\kappa_2=0<\kappa_1$) may exist and are allowed. Inequality~\eqref{eq:kappa1} is the way in which $H>0$ enters the potential theory (\Cref{lem:linear-growth}) and the classification of critical points of height functions (\Cref{lem:attach-cell}).
We write $\mathscr H=\int_\Sigma H\,dA$ and $\Area=|\Sigma|$.

We write $\overline\nabla$, $\nabla$ and $D$ for the Levi-Civita connections of $\mathbb R^3$, of $\Sigma$ and of $\mathbb S^2$.

At a point $x\in \Sigma$, 
let  $z= \nu(x)\in \mathbb S^2$ be the unit outward normal vector.
The differential $d\nu_x$ of the Gauss map is the shape operator.
We choose a local frame $x_i=\partial _ix$ of $\Sigma$.
The induced metric is $g_{ij} = \langle x_i,x_j\rangle$.
We use $\nu_i:=\partial _i\nu=h_i{}^kx_k$ where
$h_i{}^k$ is the Weingarten tensor.

The trace of $h_i{}^j$ is the mean curvature $H=\sum_{i=1}^{2}h_i{}^i$.
The determinant of $h$ is the Gaussian curvature which we denote as 
$K=\operatorname{det }h_i{}^j$.
We define the cofactor matrix
 \begin{align*}
     C^{ij}:=H\, g^{ij}-h^{ij},
\end{align*}
where $h^{ij} := g^{ik}h_{kl}g^{lj}$ is the metric raising of the second
fundamental form $h_{ij}$.
Then $C$ is the cofactor matrix of $h$. Namely,
 \begin{align*}
     C^{ik} h_{kj}=K\,\delta_j{}^i, \quad C^{ij}h_{ij} =2K.
\end{align*}
By the Codazzi property, we can show
\begin{equation}
\begin{aligned}
\nabla _i C^{ij} =0,\quad \mathrm{tr}\, C =C^{ij}g_{ij}=H.
\end{aligned}
\label{eq:divergent-free}
\end{equation}

On $\mathbb S^2$, write the operator
 \begin{align*}
    L=\Delta _{\mathbb S^2} +2
\end{align*}
and energy functional
\begin{align*}
    \mathcal E(\phi) = \int_{\mathbb S^2} (\phi^2-\frac{1}{2}|D\phi|^2) dz.
\end{align*}

For a smooth function $\phi\in C^{\infty}(\mathbb S^2)$, 
we have the following Minkowski type divergence identity.
\begin{lemma}[Divergence identity]
    \label{lem:divergence}
Given a smooth function  $\phi\in C^{\infty}(\mathbb S^2)$,
for any point $x\in \Sigma \subset \mathbb R^3$,
\begin{equation}
\begin{aligned}
    \operatorname{div}_\Sigma(C[\phi(\nu)x^\top-u D_{\mathbb S^2}\phi(\nu)])
    =H\phi-uK\, L\phi,
\end{aligned}
\label{eq:div}
\end{equation}
where $x^\top$ is the tangential component of $x$, $u=\langle x,\nu\rangle$, and for a tangent vector field
$X$ we write $(C[X])^i:=C^{ij}X_j$.
\end{lemma}
\begin{proof}
    At a point $x\in \Sigma$, we identify
\begin{align*}
    T_x\Sigma  = \nu(x)^\perp=T_{\nu(x)}\mathbb S^2 \subset \mathbb R^3.
\end{align*}
So $x_i$ is also a frame of $T_{\nu}\mathbb S^2$,
and
$D_{\mathbb S^2}\phi(\nu)$ is also a tangent vector field on $\Sigma$.

We have $x^\top = x-u\nu$ and $x^\top_i = \langle x, x_i\rangle$. 
Thus,
 \begin{align*}
    \nabla _ix^\top_j = \langle \overline\nabla _i(x-u\nu), x_j\rangle
    =g_{ij}-u h_{ij}.
\end{align*}
Thus,
\begin{equation}
\begin{aligned}
C^{ij}\nabla _ix^{\top}_j = H-2uK.
\end{aligned}
\label{eq:div-1}
\end{equation}
We also have
\begin{equation}
\begin{aligned}
    \nabla _i u= h_i{}^kx^\top_k,
\end{aligned}
\label{eq:div-2}
\end{equation}
and by the chain rule,
\begin{equation}
\begin{aligned}
    \nabla _i\phi(\nu) = D_{\nu_i}\phi = \langle D\phi(\nu),\nu_i\rangle
    =h_i{}^k \langle D\phi(\nu), x_k\rangle.
\end{aligned}
\label{eq:div-3}
\end{equation}
Moreover, $\nabla _i D\phi(\nu)=(\overline \nabla _i D\phi)^\top=D_{\nu_i}D\phi$.
Thus,
\begin{equation}
\begin{aligned}
    \nabla _iD_j\phi(\nu) = D^2\phi(\nu_i,x_j) =h_i{}^k D^2\phi(x_k,x_j).
\end{aligned}
\label{eq:div-4}
\end{equation}

We now combine these identities. Since $C^{ij}$ is symmetric, $C^{ij}h_i{}^k=Kg^{jk}$.
By~\eqref{eq:divergent-free}, \eqref{eq:div-1} and~\eqref{eq:div-3},
\begin{align*}
 \nabla_i\bigl(C^{ij}\phi(\nu)x^\top_j\bigr)
 &=C^{ij}h_i{}^k\langle D\phi(\nu),x_k\rangle x^\top_j+\phi(\nu)\,C^{ij}\nabla_ix^\top_j\\
 &=K\langle D\phi(\nu),x^\top\rangle+\phi(\nu)(H-2uK).
\end{align*}
By~\eqref{eq:divergent-free}, \eqref{eq:div-2} and~\eqref{eq:div-4},
\begin{align*}
 \nabla_i\bigl(C^{ij}u\,D_j\phi(\nu)\bigr)
 &=C^{ij}h_i{}^kx^\top_k\,D_j\phi(\nu)+u\,C^{ij}h_i{}^kD^2\phi(x_k,x_j)\\
 &=K\langle x^\top,D\phi(\nu)\rangle+uK\,\Delta_{\mathbb S^2}\phi(\nu),
\end{align*}
where in the last step $g^{jk}D^2\phi(x_k,x_j)=\Delta_{\mathbb S^2}\phi$ because $T_x\Sigma =T_{\nu(x)}\mathbb S^2$
with the same inner product. Subtracting, the terms $K\langle D\phi,x^\top\rangle$ cancel and we obtain
$H\phi-2uK\phi-uK\Delta_{\mathbb S^2}\phi=H\phi-uK\,L\phi$, which is~\eqref{eq:div}.
\end{proof}
\begin{remark}
    For $\phi\equiv1$, integrating~\eqref{eq:div} over a closed surface gives the second Minkowski formula
    $\int_\Sigma H\,dA=2\int_\Sigma K\langle x,\nu\rangle\,dA$.
    We shall use the first Minkowski formula
    \begin{equation}\label{eq:minkowski-formulas}
     \int_\Sigma H\langle x,\nu\rangle\,dA=2\Area ,
    \end{equation}
    which holds for every closed surface since $\operatorname{div}_\Sigma x^\top=2-H\langle x,\nu\rangle$ and the divergence of a tangent field integrates to zero.
\end{remark}

\section{The mean area measure and regularity}
\label{sec:general}

From now on $\Omega$ is the interior domain of $\Sigma$.

\subsection{Mean area measure \texorpdfstring{$\mu$}{mu}}
\label{subsec:mean-area-measure}

When $\Omega$ is convex and both principal curvatures are everywhere positive,
the Gauss map $z=\nu(x)$ is a diffeomorphism
and $\Sigma$ can be parametrized by
the inverse Gauss map  $x=\nu^{-1}(z)$, $z\in \mathbb S^2$.
The support function is defined as
\begin{align*}
    u(z) := x\cdot z,\quad z\in \mathbb S^2,\quad x=\nu^{-1}(z).
\end{align*}

In general, the inverse Gauss map could be multiple-valued.  

\begin{definition}\label{def:regular}
  A point $x\in \Sigma$ is a \emph{regular point} of $\nu$ if
  \begin{align*}
   d\nu_x: T_x \Sigma\to T_z\mathbb S^2    
   \end{align*}
is invertible, equivalently $K(x)\neq0$, and a \emph{singular point} otherwise. 
  Since $H>0$, the principal curvatures $\kappa_1\ge\kappa_2$ satisfy $\kappa_1>0$, 
  so a singular point has $\kappa_2=0<\kappa_1$ and is called \emph{parabolic}; there are no flat points. 

  A value $z\in\mathbb S^2$ is a \emph{regular value} if all points of $\nu^{-1}(z)$ are regular (in particular if $\nu^{-1}(z)=\emptyset$), and a \emph{singular value} if $\nu^{-1}(z)$ contains a singular point. 
  The inverse Gauss map is multivalued in general.
\end{definition}

By the inverse function theorem, the preimage $\nu^{-1}(z)$ of any regular value
is a discrete set of regular points. 
Moreover, since $\Sigma$ is compact, $\nu^{-1}(z)$ is finite for every regular value $z$,
and $\nu$ is a local diffeomorphism near each regular point.

We introduce a {\em signed} support function which plays an important role in our setup.
\begin{definition}
    \label{def:signed-support}
    Suppose $z\in\mathbb S^2$ is a  {\em regular} value as defined in~\Cref{def:regular}.
    We define the {\em signed} support function
    \begin{align*}
        \widehat u(z):= \sum_{\nu(x)=z} \mathrm{sgn}\, K(x)\, u(x),\qquad u(x)=x\cdot z. 
    \end{align*}
\end{definition}
When $\Sigma$ is strictly convex, the signed support is just the usual support function.

For convex domains, $m$-th area measures were defined in~\cite[Sec.~4.2]{Schneider2014},
cf. the previous joint work~\cite{GuanLiLi2012} of the first author.
We introduce a  {\em mean area measure} on $\mathbb S^2$ for general surfaces. 
\begin{definition}
    \label{def:mean-area-measure}
   We define the {\em mean area measure} (for convex $\Sigma$ this is $2S_1$, twice the first area measure of~\cite[Sec.~4.2]{Schneider2014}),
    \begin{align*}
        \mu = \nu_{\#}(H\, dA),
    \end{align*}
    where $\nu_{\#}$ is the push-forward by the Gauss map and 
    $dA$ is the surface area element. 
    Equivalently, for every Borel set $B \subset \mathbb S^2$,
    \begin{align*}
        \mu(B) := \int_{\nu^{-1}(B)} H\, dA.
    \end{align*}
\end{definition}
From the definition, for every continuous $\phi:\mathbb S^2\to \mathbb R$,
 \begin{align*}
    \int_{\mathbb S^2} \phi(z) d\mu(z) = \int_\Sigma\phi(\nu(x)) H(x) dA(x).
\end{align*}
In particular,
\begin{equation}
\begin{aligned}
    \mu(\mathbb S^2)=\mathscr H.
\end{aligned}
\label{eq:total-H}
\end{equation}

Suppose $z$ is a regular value of $\nu$. 
On each preimage branch, the area formula gives
 \begin{align*}
    dA = \frac{1}{|K|} dz.
\end{align*}
Thus, on an open set of regular values, the density is well-defined
\begin{align*}
    \frac{d\mu}{dz}(z) = \sum_{\nu(x)=z}\frac{H(x)}{|K(x)|}. 
\end{align*}

When both principal curvatures of $\Sigma$ are everywhere positive,
\begin{align*}
    \frac{d\mu}{dz}(z) = \frac{H(x)}{K(x)}. 
\end{align*}
Moreover, the inverse of the Weingarten tensor can be expressed in terms of the 
spherical Hessian of the support function,
\begin{align*}
    \nabla^2_{\mathbb S^2} u+u g_{\mathbb S^2} = h^{-1}
\end{align*}
and thus
\begin{align*}
    d\mu = \left(\frac{1}{\kappa_1}+\frac{1}{\kappa_2}\right) dz
    =(\Delta _{\mathbb S^2}u +2u) dz.
\end{align*}
This is the {\em mean area measure} up to a constant defined in (1.2)
of~\cite{GuanLiLi2012}.
Equivalently,
\begin{equation}
\begin{aligned}
    \mu = (\Delta _{\mathbb S^2}u +2u) dz=Lu\, dz.
\end{aligned}
\label{eq:mu-convex}
\end{equation}

\subsection{Mean area measure \texorpdfstring{$\mu$}{mu} 
in the distributional sense}
\label{subsec:dist-mean-area-measure}

For general mean-convex surfaces, 
we need to extend this relation to a Gauss map with multiple inverse branches
and possible degeneracies. 
Since the signed support $\widehat u$ may not be twice-differentiable,
we have to define the relation in the distributional sense.

We first prove the following lemma.
\begin{lemma}
    \label{lem:hat-u-area-formula}
    For any continuous $\phi\in C(\mathbb S^2)$, we have
    \begin{align*}
        \int_{\mathbb S^2} \widehat u\, \phi dz = \int_\Sigma uK\phi(\nu)dA,
        \qquad\int_{\mathbb S^2} |\widehat u| dz \le  \int_\Sigma|uK|dA.
    \end{align*}
    Moreover, $\widehat u\in L^1(\mathbb S^2)$.
\end{lemma}

\begin{proof}
The lemma follows directly from the classical area formula
applied to the Gauss map; see \cite[Sec.~3.2]{Federer1969}
or \cite[Chapter~II]{Simon1983}.  
We recall the signed and unsigned area formulas.
Let $f:\Sigma\to N$ be a smooth map between compact oriented
Riemannian manifolds of the same dimension, and let $J_f$
denote its signed Jacobian, defined by
\[
    f^*(d\mathrm{vol}_N)=J_f\,d\mathrm{vol}_\Sigma.
\]
For every continuous function $a:\Sigma\to\mathbb R$, one has
\begin{align}
    \int_N
    \left(\sum_{x\in f^{-1}(y)}
    a(x)\operatorname{sgn}J_f(x)\right)
    d\mathrm{vol}_N(y)
    &=
    \int_\Sigma a(x)J_f(x)\,d\mathrm{vol}_\Sigma(x),
    \label{eq:signed-area-formula}\\
    \int_N
    \left(\sum_{x\in f^{-1}(y)}a(x)\right)
    d\mathrm{vol}_N(y)
    &=
    \int_\Sigma a(x)|J_f(x)|\,d\mathrm{vol}_\Sigma(x).
    \label{eq:unsigned-area-formula}
\end{align}
The sums are taken at regular values $y$, where the fibers
are finite, and may be set to zero on the set of singular
values, which has measure zero by Sard's theorem.
In particular,
\[\begin{aligned}
    \int_N
    \left|\sum_{x\in f^{-1}(y)}
    a(x)\operatorname{sgn}J_f(x)\right|
    d\mathrm{vol}_N(y)
    &\le
    \int_N
    \sum_{x\in f^{-1}(y)}
    |a(x)|
    d\mathrm{vol}_N(y)
    \\&=
    \int_\Sigma |a(x)|\,|J_f(x)|\,d\mathrm{vol}_\Sigma(x).
\end{aligned}\]

    The signed Jacobian of the Gauss map is $K$, where $\Sigma$ is oriented by $\nu$ and $\mathbb S^2$ by its outward normal.
    Choose $a(x)=u(x)$, we obtain

    \[
        \int_{\mathbb S^2}|\widehat u(z)|\,dz
        \le
        \int_{\mathbb S^2}
        \sum_{\nu(x)=z}|u(x)|\,dz
        =
        \int_\Sigma |u|\,|K|\,dA
        <\infty.
    \]
    Hence $\widehat u\in L^1(\mathbb S^2)$.

    Applying the signed area formula with the weight
    $u(x)\phi(\nu(x))$, we obtain
    \[
        \int_{\mathbb S^2}\widehat u(z)\phi(z)\,dz
        =
        \int_\Sigma u(x)K(x)\phi(\nu(x))\,dA,
    \]
    as claimed.

\end{proof}

\begin{remark}
    The results in~\Cref{lem:hat-u-area-formula} are well-known for convex surfaces 
    and the inequality turns to an identity in the convex case.
\end{remark}

\begin{lemma}
    \label{lem:mu-distributional}
    The mean area measure satisfies
    \begin{equation}
    \begin{aligned}
    \mu=L\widehat u 
    \end{aligned}
    \label{eq:mu-distributional}
    \end{equation}
    in the distributional sense.
\end{lemma}
\begin{proof}
    For any $\phi\in C^{\infty}(\mathbb S^2)$, we integrate~\eqref{eq:div} over the closed surface $\Sigma$, so that the divergence term integrates to zero, and get
    \begin{align*}
       \int_\Sigma H\,\phi(\nu)\, dA=\int_\Sigma uK\, L\phi(\nu)\, dA .
    \end{align*}
    By~\Cref{lem:hat-u-area-formula} applied to $L\phi$,
    \begin{align*}
       \int_\Sigma uK\, L\phi(\nu)\, dA=\int_{\mathbb S^2}\widehat u(z)L\phi\,dz .
    \end{align*}
    By~\Cref{def:mean-area-measure}, $\int_\Sigma H\,\phi(\nu)\,dA=\int_{\mathbb S^2}\phi\,d\mu$, and therefore
    \begin{align*}
       \int_{\mathbb S^2}\phi(z)d\mu(z)=\int_{\mathbb S^2}\widehat u(z)L\phi\,dz.
    \end{align*}
    This proves~\eqref{eq:mu-distributional} in the distributional sense 
    since $L$ is formally self-adjoint on  $\mathbb S^2$.
\end{proof}

\subsection{Linear growth of \texorpdfstring{$\mu$}{mu}}
\label{subsec:linear-growth}
The potential theory of the next subsection requires one geometric input about $\mu$, which is where the mean convexity of $\Sigma$ enters the analysis: for small $r$, the mass of $\mu$ on a geodesic ball of radius $r$ is $O(r)$.
Since $\mu$ is a pushforward of $H\,dA$ by the Gauss map, this is an estimate on the area of the part of $\Sigma$ whose normals lie in the ball.

\begin{lemma}[Linear growth of $\mu$]
    \label{lem:linear-growth}
    Let $\Sigma$ be a smooth embedded closed surface in $\mathbb R^3$. 
    Suppose $H>0$ on $\Sigma$ and put $\Hmin:=\min_\Sigma H>0$.
    Then there exists a constant $C$ depending on  $\Sigma$ such that
     \begin{equation}
    \begin{aligned}
    \mu(B_r(z))\le C r, \quad z\in \mathbb S^2,\quad 0<r\le 1.
    \end{aligned}
    \label{eq:linear-growth-statement}
    \end{equation}
\end{lemma}
\begin{proof}
Fix $p_0\in \Sigma$. Since $\kappa_1+\kappa_2=H(p_0)\ge\Hmin$, the larger principal curvature
satisfies $\kappa_1\ge\frac12\Hmin$. Let $e\in T_{p_0}\Sigma\subset\mathbb R^3$ be a unit
principal vector for $\kappa_1$; we regard $e$ as a \emph{fixed} vector of $\mathbb R^3$
and set $\nu_e(p):=\langle\nu(p),e\rangle$ for $p\in \Sigma$.
Choose a chart $(s,t)$ around $p_0=(0,0)$ with $\partial_s=e$ at $p_0$. Then
\begin{equation}\label{eq:linear-growth-0}
 \partial_s\nu_e(p_0)=\langle d\nu_{p_0}(e),e\rangle=\kappa_1\ge\tfrac12\Hmin .
\end{equation}
By~\eqref{eq:linear-growth-0} and the continuity of $\partial_s\nu_e$, of the area density $dA/(ds\,dt)$ and of $H$, there are $\delta>0$ and constants $c=\frac14\Hmin$ and $\Lambda$ such that,
on $Q:=[-\delta,\delta]^2$,
\begin{equation}\label{eq:linear-growth-1}
 \partial_s\nu_e\ge c,\qquad dA\le\Lambda\,ds\,dt,\qquad H\le\Lambda .
\end{equation}

Let $z\in\mathbb S^2$ and $0<r\le1$. If $\nu(p)\in B_r(z)$, then
$|\nu_e(p)-\langle z,e\rangle|\le|\nu(p)-z|<r$. Fix $t\in[-\delta,\delta]$ and let
\[
 A_t=\bigl\{s\in[-\delta,\delta]:\ |\nu_e(s,t)-\langle z,e\rangle|<r\bigr\}.
\]
If $s_1<s_2$ both belong to $A_t$, then by the fundamental theorem of calculus and~\eqref{eq:linear-growth-1},
\[
 \nu_e(s_2,t)-\nu_e(s_1,t)=\int_{s_1}^{s_2}\partial_s\nu_e(\sigma,t)\,d\sigma\ \ge\ c\,(s_2-s_1),
\]
while the left-hand side is less than $2r$, since both values lie within $r$ of $\langle z,e\rangle$. Hence $s_2-s_1<2r/c$, so $A_t$ has length at most $2r/c$ for every $t$.
Since $H\le\Lambda$ and $dA\le\Lambda\,ds\,dt$ on $Q$, Fubini's theorem gives
\begin{align*}
 \int_{\nu^{-1}(B_r(z))\cap Q}H\,dA\ \le\ \Lambda^2\cdot2\delta\cdot\frac{2r}{c}=:C_{p_0}\,r .
\end{align*}
The constants $\delta,c,\Lambda$ depend on $p_0$ but not on $z$ or $r$.
Cover the compact surface $\Sigma$ by finitely many such rectangles $Q(p_1),\dots,Q(p_m)$
(their interiors cover $\Sigma$). Then
\begin{align*}
 \mu\bigl(B_r(z)\bigr)=\int_{\nu^{-1}(B_r(z))}H\,dA
 \le\sum_{i=1}^m\int_{\nu^{-1}(B_r(z))\cap Q(p_i)}H\,dA\le\Bigl(\sum_{i=1}^mC_{p_i}\Bigr)r .
\end{align*}
\end{proof}

\subsection{Potential theory for \texorpdfstring{$\mu$}{mu}}
\label{subsec:regularity}
By~\Cref{lem:linear-growth}, $\mu$ is a finite nonnegative Borel measure on $\mathbb S^2$ with linear growth, and we write $c_\mu:=\mu(\mathbb S^2)/(4\pi)$. In this subsection we use only these properties to prove the regularity of $\widehat u$ and the energy identities.

Our standard references are Aubin~\cite{Aubin1998} for the Green function of the Laplacian, Sobolev embedding,
and regularity of distributional solutions, and Chavel~\cite{Chavel1984} for the spectral decomposition of the Laplacian
on closed manifolds. Our $\Delta$ is the (nonpositive) Laplace--Beltrami operator on $\mathbb S^2$, as in~\cite{Chavel1984};
it differs in sign from~\cite{Aubin1998}.
We use two inputs from Aubin~\cite{Aubin1998}:
\begin{itemize}
\item[(S)] (Sobolev embedding, Chap.~2, Thm.~2.20) $H^2(\mathbb S^2)\subset C^0(\mathbb S^2)$.
\item[(Reg)] (Regularity, Chap.~3, Thm.~3.54, applied in charts) If $\varphi\in\mathcal D'(\mathbb S^2)$
 solves $L\varphi=f$ with $f\in L^2(\mathbb S^2)$, then $\varphi\in H^2(\mathbb S^2)$.
\end{itemize}
Here, $\mathcal D'(\mathbb S^2)$ denotes the space of distributions, 
the dual of $C^{\infty}(\mathbb S^2)$ ;
equalities in $\mathcal D'$ are understood by pairing with smooth test functions; thus $Lw=\mu$ means
$(w,L\phi)=\int\phi\,d\mu$ for all $\phi\in C^\infty(\mathbb S^2)$, since $L$ is formally self-adjoint; here $(f,\phi)=\int_{\mathbb S^2}f\phi\,dz$ is the $L^2$ inner product.

We use \emph{spectral description of $H^1(\mathbb S^2)$} from~\cite{Chavel1984}. 
Let $0=\lambda_1<\lambda_2<\cdots\uparrow\infty$ be the distinct eigenvalues of
$-\Delta$ on $\mathbb S^2$ and $E_j$ the corresponding eigenspaces. By~\cite[Chap.~I, Thm.~1, p.~8]{Chavel1984}, each $E_j$
is finite-dimensional and consists of smooth functions, the $E_j$ are mutually orthogonal in $L^2(\mathbb S^2)$,
and $L^2(\mathbb S^2)=\bigoplus_jE_j$. (On $\mathbb S^2$ the eigenvalues are $\ell(\ell+1)$ and the eigenspaces
are the spherical harmonics, see~\cite[Chap.~II, Sec.~4, (14)]{Chavel1984} and~\cite[Secs.~2.1, 3.3]{AtkinsonHan2012}.)
For $f\in L^2$ let $f_j$ be its orthogonal projection onto $E_j$, so $\|f\|_{L^2}^2=\sum_j\|f_j\|_{L^2}^2$
(Parseval~\cite[(47)--(48), p.~9]{Chavel1984}). For $f\in C^\infty$ and $Y\in E_j$,
Green's formula~\cite[(37), p.~6]{Chavel1984} gives $(\Delta f,Y)=(f,\Delta Y)=-\lambda_j(f,Y)$, so $(\Delta f)_j=-\lambda_jf_j$,
and by~\cite[(36)]{Chavel1984} and Parseval,
\[
 \|Df\|_{L^2}^2=-(f,\Delta f)=\sum_j\lambda_j\|f_j\|_{L^2}^2 .
\]
Hence
\begin{equation}\label{eq:H1-spectral}
 \|f\|_{H^1}^2=\|Df\|_{L^2}^2+\|f\|_{L^2}^2=\sum_j(\lambda_j+1)\|f_j\|_{L^2}^2 .
\end{equation}
Since $C^\infty$ is dense in $H^1$~\cite[Chap.~2, Thm.~2.6]{Aubin1998}, \eqref{eq:H1-spectral} holds for all
$f\in H^1$, and an $f\in L^2$ lies in $H^1$ exactly when the series is finite.

The following mollifier approach is standard in Euclidean space and we adjust it for $\mathbb S^2$.

\begin{lemma}[Mollifier]\label{lem:mollifier}
Fix $0<\varepsilon<\pi$. Let $\psi_0(s)=e^{-1/(1-s)}$ for $s<1$ and $\psi_0(s)=0$ for $s\ge1$,
so that $\psi_0\in C^\infty(\mathbb R)$, and define the mollifier kernel
\[
 k_\varepsilon(\omega,\zeta)=c_\varepsilon\,\psi_0\!\Big(\frac{1-\langle\omega,\zeta\rangle}{1-\cos\varepsilon}\Big),
 \qquad\text{where }\ \langle\omega,\zeta\rangle=\cos d(\omega,\zeta),
\]
and $c_\varepsilon>0$ is chosen so that $\int_{\mathbb S^2}k_\varepsilon(\omega,\zeta)\,d\zeta=1$
(by rotation invariance, $c_\varepsilon$ does not depend on $\omega$).
Then $k_\varepsilon$ is smooth, nonnegative, symmetric, depends only on $d(\omega,\zeta)$,
and is supported in $\{d\le\varepsilon\}$. For $f\in L^1(\mathbb S^2)$ 
and for the mean area measure $\mu$, set
\[
 T_\varepsilon f(\omega)=\int k_\varepsilon(\omega,\zeta)f(\zeta)\,d\zeta,\qquad
 T_\varepsilon\mu(\omega)=\int k_\varepsilon(\omega,\zeta)\,d\mu(\zeta),
\]
and put $c_\mu=\mu(\mathbb S^2)/(4\pi)$. Then:
\begin{enumerate}
\item[(T1)] $T_\varepsilon f$ and $T_\varepsilon\mu$ are smooth; $\|T_\varepsilon f\|_\infty\le\|f\|_\infty$;
 $T_\varepsilon1=1$; and $T_\varepsilon\mu\ge0$ with $\int_{\mathbb S^2}T_\varepsilon\mu\,dz=\mu(\mathbb S^2)$.
\item[(T2)] $\int(T_\varepsilon f)\,\phi\,dz=\int f\,T_\varepsilon \phi\,dz$ for $f,\phi\in L^1(\mathbb S^2)$, and
 $\int f\,T_\varepsilon\mu\,dz=\int T_\varepsilon f\,d\mu$ for $f\in L^1(\mathbb S^2)$.
\item[(T3)] $T_\varepsilon\Delta\phi=\Delta T_\varepsilon\phi$ for $\phi\in C^\infty(\mathbb S^2)$.
 Consequently, if $v\in C^0(\mathbb S^2)$ and $-\Delta v=\mu-c_\mu$ in $\mathcal D'(\mathbb S^2)$, then
 $-\Delta T_\varepsilon v=T_\varepsilon\mu-c_\mu$.
\item[(T4)] $T_\varepsilon f\to f$ uniformly for $f\in C^0(\mathbb S^2)$;
 $\|T_\varepsilon f\|_{H^1}\le\|f\|_{H^1}$ for $f\in H^1(\mathbb S^2)$;
 and $T_\varepsilon f\to f$ in $H^1$ for $f\in H^1(\mathbb S^2)$.
\end{enumerate}
\end{lemma}

\begin{proof}
\emph{Properties of the kernel.} Since $1-\cos d<1-\cos\varepsilon$ if and only if $d<\varepsilon$ (for $d\in[0,\pi]$),
$k_\varepsilon$ is supported in $\{d\le\varepsilon\}$. It is smooth on $\mathbb S^2\times\mathbb S^2$ because
$\psi_0$ is smooth and $\langle\omega,\zeta\rangle$ is a polynomial in the coordinates. It is nonnegative and
symmetric. Write $k_\varepsilon(\omega,\zeta)=\bar k_\varepsilon(d(\omega,\zeta))$. In particular $\int k_\varepsilon(\omega,\zeta)\,d\omega=1$
by symmetry.

(T1) Smoothness follows by differentiating under the integral sign, since all derivatives of $k_\varepsilon$ are bounded
and $\mu$ is finite. The $L^\infty$ bound and $T_\varepsilon1=1$ follow from $k_\varepsilon\ge0$ and
$\int k_\varepsilon\,d\zeta=1$. Since $\mu\ge0$, $T_\varepsilon\mu\ge0$, and by Fubini,
\[
 \int T_\varepsilon\mu\,dz=\int\Big(\int k_\varepsilon(\omega,\zeta)\,d\omega\Big)d\mu(\zeta)=\mu(\mathbb S^2).
\]

(T2) Both identities follow from Fubini and the symmetry $k_\varepsilon(\omega,\zeta)=k_\varepsilon(\zeta,\omega)$: the kernel is bounded, $\mu$ is finite and $f,\phi\in L^1$, so the double integrals converge absolutely. In the second identity $T_\varepsilon f$ is continuous, and it depends only on the class of $f$, so the integral $\int T_\varepsilon f\,d\mu$ makes sense.

(T3) The Laplacian of a function $\Phi(d(\cdot,\zeta))$ that is radial about a point of $\mathbb S^2$ equals
$\Phi''+\cot d\,\Phi'$ away from that point and its antipode. By the symmetry $d(\omega,\zeta)=d(\zeta,\omega)$,
$\Delta_\omega k_\varepsilon(\omega,\zeta)=\Delta_\zeta k_\varepsilon(\omega,\zeta)$ for $\omega\ne\pm\zeta$,
hence for all $(\omega,\zeta)$ by continuity. Therefore, for $\phi\in C^\infty$, Green's formula
\cite[(37), p.~6]{Chavel1984} on the closed surface $\mathbb S^2$ gives
\[
 \Delta T_\varepsilon\phi(\omega)=\int\Delta_\omega k_\varepsilon\,\phi\,d\zeta=\int\Delta_\zeta k_\varepsilon\,\phi\,d\zeta
 =\int k_\varepsilon\,\Delta\phi\,d\zeta=T_\varepsilon\Delta\phi(\omega).
\]
Now let $v\in C^0$ with $-\Delta v=\mu-c_\mu$ in $\mathcal D'$, and let $\phi\in C^\infty$. Then
$T_\varepsilon\phi\in C^\infty$ is an admissible test function, and by (T2), the commutation, and
$\int T_\varepsilon\phi\,dz=\int\phi\,T_\varepsilon1\,dz=\int\phi\,dz$,
\[
 \int T_\varepsilon v\,(-\Delta\phi)\,dz=\int v\,(-\Delta)T_\varepsilon\phi\,dz
 =\int T_\varepsilon\phi\,d\mu-c_\mu\int T_\varepsilon\phi\,dz
 =\int\phi\,T_\varepsilon\mu\,dz-c_\mu\int\phi\,dz .
\]
Since $T_\varepsilon v$ is smooth by (T1), this says $-\Delta T_\varepsilon v=T_\varepsilon\mu-c_\mu$ pointwise.

(T4) \emph{Uniform convergence.} Let $f\in C^0$. Since $k_\varepsilon\ge0$ has mass one and is supported in
$\{d\le\varepsilon\}$,
\[
 |T_\varepsilon f(\omega)-f(\omega)|\le\sup_{d(\omega,\zeta)\le\varepsilon}|f(\zeta)-f(\omega)|\longrightarrow0
\]
uniformly in $\omega$ as $\varepsilon\to0$, by uniform continuity of $f$ on the compact set $\mathbb S^2$.

\emph{$H^1$ contraction.} We prove three steps.

(i) \emph{$T_\varepsilon$ is an $L^2$-contraction.} By Cauchy--Schwarz and $\int k_\varepsilon(\omega,\zeta)\,d\zeta=1$,
$|T_\varepsilon f(\omega)|^2\le\int k_\varepsilon(\omega,\zeta)|f(\zeta)|^2\,d\zeta$. Integrating in $\omega$ and using
$\int k_\varepsilon(\omega,\zeta)\,d\omega=1$ gives $\|T_\varepsilon f\|_{L^2}\le\|f\|_{L^2}$.

(ii) \emph{$T_\varepsilon$ maps each $E_j$ into itself.} Let $Y\in E_j$. Then $T_\varepsilon Y$ is smooth by (T1), and by (T3),
$-\Delta T_\varepsilon Y=T_\varepsilon(-\Delta Y)=\lambda_jT_\varepsilon Y$. Hence $T_\varepsilon Y\in E_j$.

(iii) \emph{Contraction.} Let $f\in H^1$, so $f=\sum_jf_j$ in $L^2$. By (i), $T_\varepsilon f=\sum_jT_\varepsilon f_j$ in $L^2$,
with $T_\varepsilon f_j\in E_j$ by (ii); by orthogonality of the $E_j$, the $j$-th component of $T_\varepsilon f$ is
$T_\varepsilon f_j$. Since $T_\varepsilon f$ is smooth, \eqref{eq:H1-spectral} and (i) applied to each $f_j$ give
\[
 \|T_\varepsilon f\|_{H^1}^2=\sum_j(\lambda_j+1)\|T_\varepsilon f_j\|_{L^2}^2\le\sum_j(\lambda_j+1)\|f_j\|_{L^2}^2=\|f\|_{H^1}^2 .
\]

\emph{$H^1$ convergence.} Let $f\in H^1$. The $j$-th component of $T_\varepsilon f-f$ is $T_\varepsilon f_j-f_j$, so by \eqref{eq:H1-spectral},
\[
 \|T_\varepsilon f-f\|_{H^1}^2=\sum_j(\lambda_j+1)\|T_\varepsilon f_j-f_j\|_{L^2}^2 .
\]
For each fixed $j$, $f_j\in E_j\subset C^\infty$, so $T_\varepsilon f_j\to f_j$ uniformly, hence in $L^2$, by the first part of (T4).
Moreover, by (i), $\|T_\varepsilon f_j-f_j\|_{L^2}\le2\|f_j\|_{L^2}$, so the $j$-th term is bounded by
$4(\lambda_j+1)\|f_j\|_{L^2}^2$, which is summable because $f\in H^1$. By dominated convergence for series,
$\|T_\varepsilon f-f\|_{H^1}\to0$.
\end{proof}

\begin{lemma}[$\mu\in H^{-1}$ and positivity]\label{lem:dual}
Let $G_0$ be the Green function of the Laplacian from~\cite[Chap.~4, Thm.~4.13]{Aubin1998}.
Then $w_\mu(\omega):=\int G_0(\omega,\zeta)\,d\mu(\zeta)$ belongs to $C^0(\mathbb S^2)\cap H^1(\mathbb S^2)$ and
\[
 -\Delta w_\mu=\mu-c_\mu\qquad\text{in }\mathcal D'(\mathbb S^2).
\]
Consequently $\mu\in H^{-1}(\mathbb S^2)$, and $\langle\mu,\phi\rangle\ge0$ for every $\phi\in H^1$ with $\phi\ge0$ a.e.
\end{lemma}

\begin{proof}
We use: $G_0$ is symmetric, continuous off the diagonal, $|G_0|\le k(1+|\log d|)$, and,
by Green's function representation formula,
$\varphi=\bar\varphi+\int G_0\,(-\Delta\varphi)\,d\zeta$ for $\varphi\in C^2$, where $\bar\varphi=\frac1{4\pi}\int\varphi\,dz$
(the positive Laplacian of~\cite{Aubin1998} is $-\Delta$).

\emph{Continuity.} For $0<r\le1$, Fubini and~\eqref{eq:linear-growth-statement} give
\[
 \int_{B_r(\omega)}\log\frac1d\,d\mu=\log\frac1r\,\mu(B_r(\omega))+\int_0^r\frac{\mu(B_s(\omega))}{s}\,ds\le C r\Big(1+\log\frac1r\Big),
\]
uniformly in $\omega$. Hence $\sup_\omega\int|G_0|\,d\mu<\infty$. For $0<r\le\frac12$ (so that~\eqref{eq:linear-growth-statement} applies on balls of radius $2r$), take a smooth cutoff $\chi=1$ on $[0,1]$, $\chi=0$ on $[2,\infty)$, and
split $G_0=G_0\chi(d/r)+G_0(1-\chi(d/r))$: the first part contributes at most $Cr(1+\log\frac1r)$ uniformly in $\omega$, and
the second is bounded and continuous, so its integral against $\mu$ is continuous in $\omega$ by dominated convergence.
So $w_\mu$ is a uniform limit of continuous functions.

\emph{The equation.} For $\varphi\in C^\infty$, by Fubini and symmetry of $G_0$,
\[
 \int w_\mu(-\Delta\varphi)\,dz=\int(\varphi-\bar\varphi)\,d\mu=\int\varphi\,d\mu-c_\mu\int\varphi\,dz .
\]

\emph{$H^1$.} Let $w_\varepsilon=T_\varepsilon w_\mu$. By Lemma~\ref{lem:mollifier}(T3), $-\Delta w_\varepsilon=T_\varepsilon\mu-c_\mu$, so by (T1), (T2) and $\mu\ge0$,
\[
 \int|Dw_\varepsilon|^2=\int T_\varepsilon w_\varepsilon\,d\mu-c_\mu\int w_\varepsilon\,dz\le2\|w_\mu\|_\infty\,\mu(\mathbb S^2).
\]
Also $\|w_\varepsilon\|_{L^2}\le\sqrt{4\pi}\|w_\mu\|_\infty$. Thus $w_\varepsilon$ is bounded in $H^1$, and since
$w_\varepsilon\to w_\mu$ uniformly, $w_\mu\in H^1$.

\emph{$H^{-1}$ and positivity.} For $\phi\in C^\infty$,
\begin{align*}
  \int\phi\,d\mu=\int\langle Dw_\mu,D\phi\rangle\,dz+c_\mu\int\phi\,dz  ,
\end{align*}
so
\begin{align*}
  |\int\phi\,d\mu|\le(\|Dw_\mu\|_{L^2}+\sqrt{4\pi}\,c_\mu)\|\phi\|_{H^1}.  
\end{align*}
By density of $C^\infty$ in $H^1$,
$\mu$ extends to a bounded functional on $H^1$. If $\phi\in H^1$ and $\phi\ge0$, then $T_\varepsilon\phi\ge0$ is smooth,
$T_\varepsilon\phi\to\phi$ in $H^1$, and $\langle\mu,\phi\rangle=\lim_{\varepsilon\to0}\int T_\varepsilon\phi\,d\mu\ge0$.
\end{proof}

\begin{lemma}[Regularity of the signed support]\label{lem:regularity}
The mean area measure $\mu$ is an element of $H^{-1}(\mathbb S^2)$ and acts nonnegatively on nonnegative
functions of $H^1$. Moreover $\widehat u\in C^0(\mathbb S^2)\cap H^1(\mathbb S^2)$ and
\[
 2\int_{\mathbb S^2}\widehat u\,dz=\int_\Sigma H\,dA,\qquad 2\mathcal E(\widehat u)=\int_{\mathbb S^2}\widehat u\,d\mu .
\]
More precisely, let $\mathcal C=\nu(\{K=0\})$ be the compact set of singular values of $\nu$. The function $\widehat u$ of
\Cref{def:signed-support}, defined pointwise on the open set $\mathbb S^2\setminus\mathcal C$, is smooth there, and the
continuous representative coincides with it on $\mathbb S^2\setminus\mathcal C$. Henceforth $\widehat u$ denotes this continuous function.
\end{lemma}
\begin{proof}
The first assertions are Lemma~\ref{lem:dual}. By Lemma~\ref{lem:mu-distributional}, $L\widehat u=\mu$ in $\mathcal D'$.

\emph{Regularity.} Let $w_\mu$ be as in Lemma~\ref{lem:dual} and $\varphi=\widehat u+w_\mu\in\mathcal D'$. Since $\Delta w_\mu=c_\mu-\mu$,
\[
 L\varphi=\mu+(c_\mu-\mu)+2w_\mu=c_\mu+2w_\mu\in C^0\subset L^2 .
\]
By (Reg), $\varphi\in H^2$. (This can also be seen directly. Put $f:=c_\mu+2w_\mu\in L^2$. Testing
$L\varphi=f$ with $Y\in E_j$ gives $(2-\lambda_j)\langle\varphi,Y\rangle=(f,Y)$, so the projections of $\varphi$ satisfy
$\varphi_j=f_j/(2-\lambda_j)$ for $j\ne2$, while $\varphi_2\in E_2$ is smooth. Since $|2-\lambda_j|\ge(\lambda_j+1)/7$ for $j\ne2$,
$\sum_j(\lambda_j+1)^2\|\varphi_j\|_{L^2}^2<\infty$, which gives $\varphi\in H^2$ because $\|\varphi\|_{H^2}\asymp\|(1-\Delta)\varphi\|_{L^2}$ on a closed manifold; and a distribution on $\mathbb S^2$ is the $\mathcal D'$-limit of
its eigenfunction expansion, because its coefficients grow at most polynomially in $\lambda_j$ while the expansion of a test function converges in $C^\infty$.) By (S), $\varphi\in C^0$. Hence $\widehat u=\varphi-w_\mu$ in $\mathcal D'$, and the right-hand side is a function in $C^0\cap H^1$: $\varphi\in H^2\subset C^0$ and $w_\mu\in C^0\cap H^1$ by Lemma~\ref{lem:dual}, while $H^2\subset H^1$. Denote this continuous function by $\widetilde u$. Since $\widehat u\in L^1$ by Lemma~\ref{lem:hat-u-area-formula}, and two locally integrable functions that define the same distribution agree almost everywhere, $\widetilde u=\widehat u$ almost everywhere.

\emph{Mass identity.} Take $\phi\equiv1$ in $L\widehat u=\mu$, $L1=2$: $2\int\widehat u\,dz=\mu(\mathbb S^2)=\int_\Sigma H\,dA$.

\emph{Energy identity.} Let $\widehat u_\varepsilon=T_\varepsilon\widehat u\in C^\infty$. Since $\widehat u\in H^1$, the weak gradient gives
$\int\widehat u\,\Delta\widehat u_\varepsilon\,dz=-\int\langle D\widehat u,D\widehat u_\varepsilon\rangle\,dz$, so testing $L\widehat u=\mu$ with $\phi=\widehat u_\varepsilon$,
\[
 \int\widehat u_\varepsilon\,d\mu=-\int\langle D\widehat u,D\widehat u_\varepsilon\rangle\,dz+2\int\widehat u\,\widehat u_\varepsilon\,dz .
\]
As $\varepsilon\to0$, $\widehat u_\varepsilon\to\widehat u$ uniformly and in $H^1$ (Lemma~\ref{lem:mollifier}(T4)), which gives
$\int\widehat u\,d\mu=2\int\widehat u^2\,dz-\int|D\widehat u|^2\,dz=2\mathcal E(\widehat u)$.

For the last assertion let $z_0\in\mathbb S^2\setminus\mathcal C$, and write $\nu^{-1}(z_0)=\{x_1,\dots,x_m\}$ (possibly $m=0$).
By the inverse function theorem there are pairwise disjoint neighbourhoods $U_j\ni x_j$ and a neighbourhood $\Wn$ of $z_0$
such that $\nu|_{U_j}$ is a diffeomorphism onto $\Wn$ and $\operatorname{sgn}K$ is constant on $U_j$. Since $\nu(\Sigma\setminus\bigcup_jU_j)$
is compact and does not contain $z_0$, after shrinking $\Wn$ we have $\nu^{-1}(\Wn)\subset\bigcup_jU_j$. Hence on $\Wn$,
$\widehat u(z)=\sum_j\operatorname{sgn}K(x_j)\,\langle(\nu|_{U_j})^{-1}(z),z\rangle$ is smooth. The continuous function $\widetilde u=\varphi-w_\mu$ agrees
with $\widehat u$ almost everywhere, as shown above, and in particular almost everywhere on the open set $\mathbb S^2\setminus\mathcal C$. Both are continuous there, so they agree at every point of $\mathbb S^2\setminus\mathcal C$.
\end{proof}

\begin{lemma}[A spectral inequality for $\mathcal E$]\label{lem:E-inequality}
For every $V\in H^1(\mathbb S^2)$,
\[
 \mathcal E(V)\le\frac1{4\pi}\Big(\int_{\mathbb S^2}V\,dz\Big)^2,
\]
with equality if and only if $V=c+a\cdot z$ for some $c\in\mathbb R$, $a\in\mathbb R^3$.
\end{lemma}
\begin{proof}
Let $0=\lambda_1<\lambda_2=2<\lambda_3=6<\cdots$ be the distinct eigenvalues of $-\Delta$ on $\mathbb S^2$
(namely $\ell(\ell+1)$,~\cite[Chap.~II, Sec.~4, (14)]{Chavel1984}). The eigenspace $E_1$ is the constants and $E_2$ is spanned
by $z_1,z_2,z_3$ (\cite[Prop.~1, p.~35]{Chavel1984}). By~\eqref{eq:H1-spectral},
\[
 \mathcal E(V)=\sum_j\Big(1-\frac{\lambda_j}2\Big)\|V_j\|_{L^2}^2 ,
\]
where the coefficient is $1$ for $j=1$, $0$ for $j=2$, and $\le-2$ for $j\ge3$. Thus
$\mathcal E(V)\le\|V_1\|_{L^2}^2=\frac1{4\pi}(\int V\,dz)^2$, with equality iff $V_j=0$ for all $j\ge3$, i.e.\
$V\in E_1\oplus E_2=\{c+a\cdot z\}$.
\end{proof}

Lemma~\ref{lem:E-inequality} is the case of the unit ball
of the reverse Cauchy--Schwarz inequality 
that underlies Hilbert's proof of Minkowski's quadratic inequality: 
for $n=3$ and the unit ball the operator $\mathsf A$ of~\cite[Thm.~5.1]{ShenfeldVanHandel} equals $\tfrac16(\Delta+2)$, 
with $\mathsf A\mathbf 1=\tfrac13\mathbf 1$ and $\ker\mathsf A$ the linear functions (see~\cite[Sec.~5.1]{ShenfeldVanHandel}). 
For the round sphere the required spectral information follows directly from the
expansion in spherical harmonics, which is how we prove it.

\begin{remark}[Minkowski's inequality for convex surfaces]\label{rem:convexcase}
Assume both principal curvatures of $\Sigma$ are everywhere positive. Then $\nu$ is a diffeomorphism, $\widehat u(\nu(x))=u(x)$, so $\widehat u$ is the support function, and
Minkowski's formula $\int_\Sigma uH\,dA=2\Area$ gives $\mathcal E(\widehat u)=\Area$, 
while the mass identity gives $2\int_{\mathbb S^2}\widehat u\,dz=\mathscr H$. 
Lemma~\ref{lem:E-inequality} then yields
\[
16\pi \Area \le \mathscr H^2,
\]
with equality if and only if $\Sigma$ is a round sphere. 
This is Minkowski's inequality~\cite{Minkowski1903}. 
There are three routes to it for convex surfaces.
\begin{enumerate}
\item \emph{Mixed volumes.} Minkowski obtained it as a limiting case of the Brunn--Minkowski inequality, 
  through the Steiner formula for $Q+\varepsilon B$ ($Q$ a convex body); 
  see~\cite[Secs.~49, 52]{BonnesenFenchel1934},~\cite{BuragoZalgaller1988} and~\cite{Schneider2014}.
 Favard gave another proof via a Bonnesen-type inequality for mixed volumes~\cite[Sec.~19]{BonnesenFenchel1934}.
\item \emph{Hilbert's spectral method.} For smooth bodies the mixed volumes are quadratic forms in the support functions, and
 Hilbert proved a reverse Cauchy--Schwarz inequality for this form from the spectral gap of the associated second-order elliptic
 operator, which is also the foundation of the Aleksandrov--Fenchel inequality; 
 see~\cite[Secs.~3--4]{ShenfeldVanHandel} and~\cite[Sec.~52]{BonnesenFenchel1934}.
\item \emph{Poincar\'e inequalities on the sphere.} Following Hurwitz's proof of the isoperimetric inequality from Wirtinger's
 inequality, one applies Poincar\'e-type inequalities obtained from spherical harmonics to the support function~\cite{Kwong2021};
 see also~\cite{Izmestiev2022} for the connection between the second Minkowski inequality, Wirtinger's inequality and the spectrum of the Laplacian.
\end{enumerate}
For strictly convex $\Sigma$ our argument follows Hilbert's idea: the operator is $L=\Delta+2$, and its spectral gap gives
Lemma~\ref{lem:E-inequality}. The new point is that $\widehat u$, the equation $L\widehat u=\mu$, and the identities of
Lemma~\ref{lem:regularity} remain meaningful for non-convex mean-convex surfaces.

Beyond convexity, Gibbons~\cite{Gibbons1997} discussed the inequality as the isoperimetric
inequality for black holes, citing Trudinger~\cite{Trudinger1994}.
For the results known for mean-convex surfaces, see \Cref{sec:introduction}.
\end{remark}

\section{Height filtrations of mean-convex domains}\label{sec:topology}

Throughout this section, $\Omega$ is the interior domain of $\Sigma$ and $\nu$ the outward normal. Homology has coefficients in $\mathbb Q$, and $\beta_k=\dim H_k$; thus $\beta_0$ is the number of connected components. We write $u_c(z)=\max_{\overline\Omega}\langle x,z\rangle$ for the support function of the convex hull of $\Omega$.

The signed support function $\widehat u$ of Section~\ref{sec:general} is a sum over the preimages of a direction $z$ under the Gauss map, weighted by $\operatorname{sgn}K$.
For a generic direction $z$, these preimages are exactly the boundary critical points of the height function $\langle x,z\rangle$ at which the superlevel sets
\[
 F_t(z)=\overline\Omega\cap\{\langle x,z\rangle\ge t\}
\]
change their topology, and $\operatorname{sgn}K$ records whether the change adds a vertex or an edge. The purpose of this section is to turn this observation into a formula for $\widehat u(z)$ in terms of
the numbers of components of the sets $F_t(z)$. In Section~\ref{subsec:height} we show that, for almost every direction $z$, the sets $F_t(z)$ are built from cells of dimension at most one.
In Section~\ref{subsec:uhat-sphere} we count their components and derive the formula for $\widehat u$ when $\Sigma$ is a sphere.

\subsection{Boundary attachments and heights}
\label{subsec:height}

For a direction $z\in\mathbb S^2$ let $f_z(x)=-\langle x,z\rangle$. Its sublevel sets are the height superlevels
\begin{align*}
 F_t(z)=\overline\Omega\cap\{\langle x,z\rangle\ge t\}=\overline\Omega\cap\{f_z\le-t\}.
\end{align*}
Note that $F_t(z)$ is a sublevel set of a smooth function on the manifold with boundary $\overline\Omega$, which is the setting of boundary Morse theory.
Since $\nabla f_z=-z\ne0$, $f_z$ has no critical points in the interior of $\Omega$.
A point $p\in \Sigma$ is a \emph{boundary critical point} of $f_z$ if $p$ is a critical point of the restriction $f_z|_\Sigma$, that is, if the tangential part of $\nabla f_z$ vanishes at $p$.
Since $T_p\Sigma =\nu(p)^\perp$, this holds if and only if $\nu(p)=\pm z$. We call $p$ \emph{active} for $z$ if $\nu(p)=z$ and
\emph{inactive} if $\nu(p)=-z$. The \emph{height} of such a point is $\langle p,z\rangle$,
and a value $t$ is \emph{regular} if it is not a height of a boundary critical point.

A smooth function on a compact manifold with boundary is called an $m$-function if it and its restriction to the boundary have only nondegenerate critical points
and it has no critical points near the boundary~\cite[Sec.~1, p.~179]{Hajduk1981}. For $z\notin\mathcal C\cup(-\mathcal C)$, with $\mathcal C$ the set of
singular values of $\nu$ (\Cref{lem:regularity}), $f_z$ is such a function and has no interior critical points.
Following~\cite[Sec.~2, p.~180]{Hajduk1981}, a boundary critical point at which $f_z|_\Sigma$ has index $q$ is given the index $(q,\varepsilon)$, with
$\varepsilon=+1$ if $\nabla f_z$ points outward and $\varepsilon=-1$ if it points inward. An $m$-function determines a decomposition of the manifold into
handles of these indices~\cite[pp.~182--183]{Hajduk1981}, and attaching a boundary handle leaves the homotopy type unchanged if and only if its sign
is $+$~\cite[proof of Thm.~1(b), p.~184]{Hajduk1981}. Since $\nabla f_z=-z$, the gradient points inward exactly at active points. Hence the homotopy
type of $\{f_z\le c\}$ changes only at active points, where a cell of dimension equal to the index of $f_z|_\Sigma$ is attached; at inactive points
it does not change.
See also~\cite{JankowskiRubinsztein1972,Braess1974} and the expositions~\cite{Laudenbach2011,BNR2016}.
More specifically, we give the following cell attachment lemma.

\begin{lemma}\label{lem:attach-cell}
Assume $H>0$ on $\Sigma$. Suppose all critical points of $f_z|_\Sigma$ are nondegenerate and have distinct critical values.
As $t$ decreases, the sets $F_t(z)$ change as follows:
\begin{enumerate}
\item at each point with $\nu=z$ and $K>0$, a $0$-cell is attached (a new component appears);
\item at each point with $\nu=z$ and $K<0$, a $1$-cell is attached; it either joins two components of the previous set or, if both of its
 endpoints lie in one component, creates a new class in $H_1$;
\item points with $\nu=-z$ do not change the homotopy type.
\end{enumerate}
Moreover $F_t(z)=\overline\Omega$ for $t\le\min_{\overline\Omega}\langle x,z\rangle$ and $F_t(z)=\emptyset$ for $t>u_c(z)$.
\end{lemma}

\begin{proof}
Since $f_z$ has no interior critical points, the homotopy type of $F_t(z)$ can only change when $t$ passes a critical value
of $f_z|_\Sigma$, that is, a value $t=\langle p,z\rangle$ with $\nu(p)=\pm z$. By nondegeneracy, there are finitely many such points, and by distinctness of the values
they are crossed one at a time.

\emph{Critical point that matters.} Let $p\in \Sigma$ be critical. Take coordinates $(y,s)$ near $p$ with $y\in T_p\Sigma $ and $s\ge0$ the
coordinate along the inward normal $-\nu$. Since $\nabla f_z=-z$, the derivative of $f_z$ in the inward direction at $p$ is
$\langle-z,-\nu(p)\rangle=\langle z,\nu(p)\rangle=\pm1$. Since $\partial_sf_z\ne0$, we may choose the coordinates so that $f_z=f_z(p)+Q(y)\pm s$, where $Q$ is a nondegenerate quadratic form of index $q=\operatorname{ind}_p(f_z|_\Sigma)$ (cf.~\cite[Sec.~2]{Hajduk1981}).
If $\nu(p)=z$, the sign is $+$: $f_z$ increases into $\Omega$, and $\{f_z\le c\}$ deformation retracts, by pushing $s$ to $0$, onto $\{Q\le c-f_z(p)\}$, so that crossing $c=f_z(p)$ attaches a cell of dimension $q$.
If $\nu(p)=-z$, the sign is $-$, and the sublevel sets just below and just above $f_z(p)$ are homotopy equivalent. This gives (3).

\emph{The index at $\nu(p)=z$.} Write $\Sigma$ locally as a graph over $T_p\Sigma $: $x=p+y+\phi(y)\nu(p)$ with
$\phi(y)=-\tfrac12h_p(y,y)+O(|y|^3)$ (the sign follows from $\nu_i=h_i{}^kx_k$). Then
$f_z|_\Sigma=f_z(p)+\tfrac12h_p(y,y)+O(|y|^3)$, so the Hessian of $f_z|_\Sigma$ at $p$ is $h_p$ and nondegeneracy means $K(p)\ne0$.
Let $\kappa_1\ge\kappa_2$ be the principal curvatures. The index is the number of negative ones. Since $\kappa_1+\kappa_2=H>0$,
\begin{itemize}
\item $K>0$ forces $\kappa_1,\kappa_2>0$, so the index is $0$;
\item $K<0$ forces $\kappa_2<0<\kappa_1$, so the index is $1$;
\item $\kappa_1,\kappa_2<0$ is impossible.
\end{itemize}
This gives (1) and (2).
\end{proof}

\paragraph{Genericity of the directions.}
Let $\mathcal C=\nu(\{K=0\})$ be the set of singular values of the Gauss map. By Sard's theorem $\mathcal C$ is a compact null set.
For $z\notin\mathcal C\cup(-\mathcal C)$ all critical points of $f_z|_\Sigma$ are nondegenerate: the Hessian of $f_z|_\Sigma$ at a point with $\nu=z$ is $h$ and at a point with $\nu=-z$ is $-h$,
and in both cases its determinant is $K\ne0$.

Fix such a $z_0$. The set $\nu^{-1}(\pm z_0)=\{x_1,\dots,x_m\}$ is finite, with $\nu(x_j)=\varepsilon_jz_0$, $\varepsilon_j=\pm1$.
By the inverse function theorem there are pairwise disjoint neighbourhoods $U_j\ni x_j$ in $\Sigma$ and a neighbourhood $\Wn$ of $z_0$ such that $\nu|_{U_j}$ maps $U_j$ diffeomorphically onto $\varepsilon_j\Wn$.
Since $\Sigma\setminus\bigcup_jU_j$ is compact and its image under $\nu$ contains neither $z_0$ nor $-z_0$, 
after shrinking $\Wn$ we have $\nu^{-1}(\pm \Wn)\subset\bigcup_jU_j$.
Hence, for $z\in \Wn$, the boundary critical points of $f_z$ are exactly the points $p_j(z)=(\nu|_{U_j})^{-1}(\varepsilon_jz)$, $1\le j\le m$,
all defined on the same neighbourhood $\Wn$ and smooth in $z$. They are pairwise distinct, because they lie in the disjoint sets $U_j$, and they are distinct as points of $\mathbb R^3$ because $\Sigma$ is embedded.

Since $\nu(p_j(z))=\varepsilon_jz$, we have $T_{p_j}\Sigma=\nu(p_j)^\perp=z^\perp=T_z\mathbb S^2$. In particular, the component $p_j^\top$ of $p_j$ tangent to $\Sigma$ is also
the component of $p_j$ tangent to $\mathbb S^2$ at $z$. 
The height $u_j(z)=\langle p_j(z),z\rangle$ satisfies
\[
 \nabla_{\mathbb S^2}u_j=p_j^\top ,
\]
because $dp_j(v)\in T_{p_j}\Sigma=z^\perp$ for $v\in T_z\mathbb S^2$, so $du_j(v)=\langle dp_j(v),z\rangle+\langle p_j,v\rangle=\langle p_j,v\rangle$.
Hence, for $i\ne j$, $\nabla_{\mathbb S^2}(u_i-u_j)=p_i^\top-p_j^\top=(p_i-p_j)^\top$. If $u_i(z)=u_j(z)$, then $\langle p_i-p_j,z\rangle=0$, so $p_i-p_j$ is already tangent and
\[
 \nabla_{\mathbb S^2}\bigl(u_i-u_j\bigr)(z)=p_i(z)-p_j(z)\ne0 .
\]
Thus $0$ is a regular value of $u_i-u_j$ on $\Wn\subset\mathbb S^2$, and $\{u_i-u_j=0\}$ is a smooth embedded curve (possibly empty), in particular a null set.
The open set $\mathbb S^2\setminus(\mathcal C\cup(-\mathcal C))$ is second countable, hence Lindel\"of, so the neighbourhoods $\Wn$ constructed above, one around each $z_0$, have a countable subfamily that still covers it. In each member of this family the set where two of the heights $u_i,u_j$ agree is a closed embedded $1$-submanifold of $\Wn$ (possibly empty), hence null, and a countable union of null sets is null. Thus the set $\mathcal T$ of directions with two boundary critical points of equal height is null.

By the preceding discussion, the hypotheses of Lemma~\ref{lem:attach-cell} hold for all $z\in\mathcal G:=\mathbb S^2\setminus\mathcal N$, where
$\mathcal N=\mathcal C\cup(-\mathcal C)\cup\mathcal T$ is a null set.

\subsection{The signed support function of a mean-convex sphere}
\label{subsec:uhat-sphere}
Recall that for a regular value $z$ of the Gauss map,
\[
 \widehat u(z)=\sum_{\nu(x)=z}\operatorname{sgn}K(x)\,\langle x,z\rangle
\]
(Definition~\ref{def:signed-support}). Fix $z\in\mathcal G$. By Lemma~\ref{lem:attach-cell}, the points of $\nu^{-1}(z)$ are exactly the boundary critical points of $f_z$ at which
a cell is attached: the points with $K>0$ attach $0$-cells, which we call \emph{births}, and the points with $K<0$ attach $1$-cells, which we call \emph{saddles}.
For $t\in\mathbb R$ let $N^+(t)$ and $N^-(t)$ be the numbers of births and of saddles of height $\ge t$. A saddle is \emph{merging} if its $1$-cell joins two different components of the set built so far, and \emph{loop-closing}
if both its endpoints lie in the same component; let $N^-_{\rm merge}(t)$ and $N^-_{\rm loop}(t)$ be the numbers of merging and of loop-closing saddles of height $\ge t$, so that $N^-=N^-_{\rm merge}+N^-_{\rm loop}$.
Then
\[
 \widehat u(z)=\sum_{\text{births}}\langle x,z\rangle-\sum_{\text{saddles}}\langle x,z\rangle .
\]
For spheres, \Cref{prop:uhat-sphere} expresses this sum in terms of the component count and a reference height $T_0$ below the domain.

\begin{lemma}\label{lem:components}
For $z\in\mathcal G$ and every regular value $t$,
\[
 \beta_0\bigl(F_t(z)\bigr)=N^+(t)-N^-_{\rm merge}(t).
\]
\end{lemma}

\begin{proof}
By Lemma~\ref{lem:attach-cell}, $F_t(z)$ is obtained up to homotopy from the empty set by attaching, in order of decreasing height, one $0$-cell for each birth and one $1$-cell for each saddle of height $\ge t$; points with $\nu=-z$ change nothing.
Attaching a $0$-cell adds a component. Attaching a $1$-cell lowers the number of components by one if it joins two components, and leaves it unchanged if both its endpoints lie in one component.
\end{proof}

\begin{lemma}\label{lem:no-loops}
Let $\Sigma$ be a sphere with $H>0$ and $z\in\mathcal G$. Then every saddle of $z$ is merging, that is, $N^-_{\rm loop}\equiv0$, and
$N^+(t)-N^-(t)=\beta_0\bigl(F_t(z)\bigr)$ for every regular $t$. In particular, if $T_0<\min_{\overline\Omega}\langle x,z\rangle$, then $N^+(T_0)-N^-(T_0)=1$.
\end{lemma}

\begin{proof}
Write $N^\pm=N^\pm(T_0)$ for the total numbers. Since $z$ is a regular value of $\nu$, $N^+-N^-=\sum_{\nu(x)=z}\operatorname{sgn}K(x)=\deg\nu$, where we orient $\Sigma$ by $\nu$ and $\mathbb S^2$ by its outward normal, so that $\operatorname{sgn}\det d\nu_x=\operatorname{sgn}K(x)$, and
$\deg\nu$ is independent of the regular value~\cite{Milnor1997}.
Moreover $\int_\Sigma K\,dA=\int_\Sigma\nu^*dz=4\pi\deg\nu$, and by the Gauss--Bonnet theorem $\int_\Sigma K\,dA=2\pi\chi(\Sigma)=4\pi$ for a sphere. Hence $\deg\nu=1$, that is, $N^+-N^-=1$.
On the other hand $F_{T_0}(z)=\overline\Omega$ is connected, so Lemma~\ref{lem:components} at $t=T_0$ gives $1=N^+-N^-_{\rm merge}$. Subtracting, $N^-_{\rm loop}=N^--N^-_{\rm merge}=N^--N^++1=0$.
Since $N^-_{\rm loop}(t)$ counts the loop-closing saddles of height $\ge t$, it is nonnegative and nonincreasing in $t$, and $N^-_{\rm loop}(T_0)$ is the total number of loop-closing saddles. Thus $0\le N^-_{\rm loop}(t)\le N^-_{\rm loop}(T_0)=0$, that is, $N^-_{\rm loop}(t)=0$ for every $t$, and Lemma~\ref{lem:components} gives $\beta_0(F_t(z))=N^+(t)-N^-(t)$.
\end{proof}

\begin{remark}
For a surface of genus $g$ with $H>0$ the same computation gives $\deg\nu=1-g$, hence $N^-_{\rm loop}=g$ in every generic direction, so a surface of positive genus always has loop-closing saddles. Thus the component count used in Section~\ref{sec:spheres} no longer gives the comparison $\widehat u\ge u_c$.
\end{remark}

\begin{remark}\label{rem:torus}
The comparison $\widehat u\ge u_c$ fails for every circular torus of revolution, including those with $R>2r$, for which $H>0$. Let $x(a,\varphi)=\bigl((R+r\cos a)\cos\varphi,(R+r\cos a)\sin\varphi,r\sin a\bigr)$, $0<r<R$, so that $\nu=(\cos a\cos\varphi,\cos a\sin\varphi,\sin a)$ and $\operatorname{sgn}K=\operatorname{sgn}\cos a$, and let $z=(\sin\theta,0,\cos\theta)$ with $0<\theta<\frac\pi2$. The only points with $\nu=z$ are $a=\frac\pi2-\theta$, $\varphi=0$, where $K>0$ and $\langle x,z\rangle=R\sin\theta+r$, and $a=\frac\pi2+\theta$, $\varphi=\pi$, where $K<0$ and $\langle x,z\rangle=r-R\sin\theta$. Hence $\widehat u(z)=2R\sin\theta$, while $u_c(z)=\max_a\,[R\sin\theta+r\sin(a+\theta)]=R\sin\theta+r$, so $\widehat u(z)-u_c(z)=R\sin\theta-r<0$ when $\sin\theta<r/R$.
Since $\deg\nu=0$, $\widehat u$ does not change under translations, while $u_c$ changes by $\langle b,z\rangle$. For the torus above $\widehat u(-z)=\widehat u(z)$ and $u_c(-z)=u_c(z)$, and $u_c(z)+u_c(-z)$ is unchanged by translations, so $\widehat u\ge u_c$ fails at $z$ or at $-z$ in every position.
\end{remark}

\begin{proposition}\label{prop:uhat-sphere}
Let $\Sigma$ be a sphere with $H>0$. For every $z\in\mathcal G$ and every $T_0<\min_{\overline\Omega}\langle x,z\rangle$,
\begin{equation}\label{eq:uhat-sphere}
 \widehat u(z)=T_0+\int_{T_0}^{u_c(z)}\beta_0\bigl(F_t(z)\bigr)\,dt .
\end{equation}
\end{proposition}

\begin{proof}
Let $u^+_1,\dots,u^+_{N^+}$ be the heights $\langle x,z\rangle$ of the births and $u^-_1,\dots,u^-_{N^-}$ those of the saddles, where $N^\pm=N^\pm(T_0)$; the signs refer to the sign of $K$.
All of them exceed $T_0$. By definition, $\widehat u(z)=\sum_ju^+_j-\sum_ku^-_k$.
Since $N^+(t)=\sum_j\mathbf 1_{\{u^+_j\ge t\}}$ and $u^+_j=T_0+\int_{T_0}^\infty\mathbf 1_{\{u^+_j\ge t\}}\,dt$, summing over $j$ gives
\[
 \sum_ju^+_j=N^+T_0+\int_{T_0}^\infty N^+(t)\,dt,
\]
and similarly for the $u^-_k$ and $N^-(t)$. Consequently, using $N^+-N^-=1$ (Lemma~\ref{lem:no-loops}),
\[
 \widehat u(z)=T_0\,(N^+-N^-)+\int_{T_0}^\infty\bigl(N^+(t)-N^-(t)\bigr)\,dt=T_0+\int_{T_0}^\infty\beta_0\bigl(F_t(z)\bigr)\,dt ,
\]
where the last step is Lemma~\ref{lem:no-loops} again, at all $t$ that are not critical heights, hence at all but finitely many $t$. Finally $F_t(z)=\emptyset$ for $t>u_c(z)$, so $\beta_0=0$ there.
\end{proof}

\begin{remark}[Two checks]\label{rem:two-checks}
For a dumbbell with the axis perpendicular to $z$, with births $u^+_1>u^+_2$ and a neck saddle of height $u^-_1<u^+_2$,
$\beta_0(F_t)$ equals $1$, $2$, $1$ on $(u^+_2,u^+_1)$, $(u^-_1,u^+_2)$, $(T_0,u^-_1)$,
and the formula gives $\widehat u=u^+_1+u^+_2-u^-_1$. For a convex surface there is one birth and no saddle, and $\widehat u=u^+_1=u_c$.
\end{remark}

\section{Minkowski's inequality for mean-convex spheres}
\label{sec:spheres}
In this section $\Omega$, $\Sigma$, $\nu$, $u_c$ and $F_t(z)$ are as in Section~\ref{sec:topology}, and in addition we assume that $\Sigma$ is a sphere.
Then the formula~\eqref{eq:uhat-sphere} for $\widehat u$ in terms of the numbers of components of the sets $F_t(z)$ gives $\widehat u\ge u_c$, because $F_t(z)\ne\emptyset$ for $t\le u_c(z)$.
This is the only topological input needed: combined with Minkowski's integral formula and the spectral inequality for $\mathcal E$ from Section~\ref{sec:general}, it yields
Minkowski's inequality $\mathscr H^2\ge16\pi\mathscr A$, where $\mathscr H=\int_\Sigma H\,dA$ is the total mean curvature and $\mathscr A$ the area of $\Sigma$.

In Section~\ref{subsec:comparison} we prove the comparison $\widehat u\ge u_c$, and in Section~\ref{subsec:genus0} we prove the inequality and the equality case.

\subsection{The comparison 
\texorpdfstring{$\widehat u\ge u_c$}{u-hat >= u c} for spheres}
\label{subsec:comparison}

Formula~\eqref{eq:uhat-sphere} compares $\widehat u(z)$ with the largest height $u_c(z)$ by comparing the number $\beta_0(F_t(z))$ of components with $1$.

\begin{proposition}\label{prop:comparison}
If $\Sigma$ is a sphere with $H>0$, then $\widehat u\ge u_c$ on $\mathbb S^2$. More precisely, for every $z\in\mathcal G$ and $T_0<\min_{\overline\Omega}\langle x,z\rangle$,
\begin{equation}\label{eq:u-minus-uc}
 \widehat u(z)-u_c(z)=\int_{T_0}^{u_c(z)}\bigl(\beta_0(F_t(z))-1\bigr)\,dt\ \ge\ 0 .
\end{equation}
\end{proposition}

\begin{proof}
Let $z\in\mathcal G$. By Proposition~\ref{prop:uhat-sphere}, $\widehat u(z)=T_0+\int_{T_0}^{u_c(z)}\beta_0\bigl(F_t(z)\bigr)\,dt$, and subtracting $u_c(z)=T_0+\int_{T_0}^{u_c(z)}1\,dt$ gives~\eqref{eq:u-minus-uc}. The integrand is $\ge0$, because $F_t(z)\ne\emptyset$ for $t\le u_c(z)$ (it contains a point at which the maximum of $\langle x,z\rangle$ is attained),
so $\beta_0\ge1$. Thus $\widehat u\ge u_c$ on $\mathcal G$.

The set $\mathcal G$ has full measure, hence is dense. Since $\widehat u$ is continuous and agrees on $\mathcal G\subset\mathbb S^2\setminus\mathcal C$ with the pointwise sum used above (Lemma~\ref{lem:regularity}), and $u_c$ is Lipschitz, the inequality holds on all of $\mathbb S^2$.
\end{proof}

\begin{remark}
For $z\in\mathcal G$, \eqref{eq:u-minus-uc} gives $\widehat u(z)=u_c(z)$ if and only if $F_t(z)$ is connected at every regular height $t<u_c(z)$, since the component count is constant between consecutive critical heights. This also gives connectedness at each critical height $t\le u_c(z)$ by writing $F_t(z)$ as the nested intersection of the compact connected sets $F_{t_j}(z)$ for regular $t_j\uparrow t$. The deficit $\widehat u(z)-u_c(z)$ is the integral of the number of
\emph{extra} components of the superlevel sets. 
For the dumbbell of \Cref{rem:two-checks}, 
with births $u^+_1>u^+_2$ and a neck saddle of height $u^-_1<u^+_2$, 
there are two components on $(u^-_1,u^+_2)$, and
$\widehat u-u_c=u^+_2-u^-_1$, 
which agrees with $\widehat u=u^+_1+u^+_2-u^-_1$ and $u_c=u^+_1$.
\end{remark}

\subsection{Proof of the inequality for mean-convex spheres}
\label{subsec:genus0}

\begin{theorem}\label{thm:spheres}
  Let $\Sigma$ be a sphere with $H>0$.
Then, with $\Area=|\Sigma|$ and $\mathscr H=\int_\Sigma H\,dA$,
\[
 \mathscr H^2\ \ge\ 16\pi \Area,\qquad\text{equivalently}\qquad\Bigl(\int_\Sigma H_m\,dA\Bigr)^2\ge4\pi \Area,\quad H_m=\tfrac12H ,
\]
with equality if and only if $\Sigma$ is a round sphere.
\end{theorem}

\begin{proof}
Let $u(x)=\langle x,\nu(x)\rangle$. Minkowski's formula~\eqref{eq:minkowski-formulas} gives $2\Area=\int_\Sigma uH\,dA$. Since $x\in\overline\Omega$, $u(x)\le u_c(\nu(x))$, and $H>0$, so
\begin{equation}\label{eq:chain}
 2\Area\ \le\ \int_\Sigma u_c(\nu(x))\,H\,dA\ =\ \int_{\mathbb S^2}u_c\,d\mu\ \le\ \int_{\mathbb S^2}\widehat u\,d\mu\ =\ 2\mathcal E(\widehat u).
\end{equation}
Here the equality uses $\mu=\nu_\#(H\,dA)$, the second inequality uses $\mu\ge0$ and $\widehat u\ge u_c$ (Proposition~\ref{prop:comparison}), and the last equality is Lemma~\ref{lem:regularity}.
By Lemma~\ref{lem:E-inequality} and the mass identity $\int\widehat u\,dz=\tfrac12\mathscr H$ (Lemma~\ref{lem:regularity}),
\begin{equation}\label{eq:hilbert-step}
 \mathcal E(\widehat u)\le\frac1{4\pi}\Bigl(\int\widehat u\,dz\Bigr)^2=\frac{\mathscr H^2}{16\pi}.
\end{equation}
Combining, $\Area\le\mathscr H^2/(16\pi)$.

\emph{Equality.} Suppose $\mathscr H^2=16\pi\Area$. Then equality holds in~\eqref{eq:chain} and~\eqref{eq:hilbert-step}. By the equality case of Lemma~\ref{lem:E-inequality}, $\widehat u=c+\langle a,z\rangle$ with $c=\frac1{4\pi}\int\widehat u\,dz=\mathscr H/(8\pi)>0$.
Since $L\widehat u=\mu$ in $\mathcal D'$ (Lemma~\ref{lem:regularity}) and $L(c+\langle a,z\rangle)=2c$, we get $\mu=2c\,dz$. Equality in the second inequality of~\eqref{eq:chain} gives $\int(\widehat u-u_c)\,d\mu=2c\int(\widehat u-u_c)\,dz=0$, and since $\widehat u-u_c\ge0$ is continuous, $\widehat u=u_c$.
Thus $u_c(z)=c+\langle a,z\rangle$ is the support function of the ball $\overline B_c(a)$, and $\hull\overline\Omega=\overline B_c(a)$.
Equality in the first inequality of~\eqref{eq:chain} gives $\int_\Sigma\bigl(u_c(\nu)-u\bigr)H\,dA=0$ with a nonnegative continuous integrand and $H>0$, so $\langle x,\nu(x)\rangle=u_c(\nu(x))=c+\langle a,\nu(x)\rangle$, that is, $\langle x-a,\nu(x)\rangle=c$ for all $x\in\Sigma$.
Since $x\in\overline B_c(a)$, the Cauchy--Schwarz inequality gives $c=\langle x-a,\nu\rangle\le|x-a|\le c$, so $|x-a|=c$ and $x-a=c\,\nu(x)$. Hence $\Sigma\subset\partial B_c(a)$.
A closed surface contained in the connected surface $\partial B_c(a)$ is open in it (invariance of domain) and closed, so $\Sigma=\partial B_c(a)$. Conversely, round spheres give equality.
\end{proof}

\begin{remark}
For convex $\Sigma$ one has $\widehat u=u_c$ and the proof reduces to the classical Hilbert argument,  
see~\cite[Secs.~3--4]{ShenfeldVanHandel} and~\cite[Sec.~52]{BonnesenFenchel1934}.
\end{remark}

\section{Hypersurfaces: the two top quermassintegrals}
\label{sec:higher}

The proof of \Cref{thm:spheres} uses the dimension at only a few places: the algebra of the principal curvatures, the growth of the area measure, the potential theory on the sphere, the spectral gap, and the topological count of \Cref{lem:no-loops}. In this section we show that, with these places adjusted, the same argument proves the inequality between the two top quermassintegrals of $(n-1)$-convex hypersurfaces diffeomorphic to a sphere. For $n=2$ it reduces to \Cref{thm:spheres}, so we assume $n\ge3$ whenever the dimension matters.

\paragraph{Setting.}
Let $n\ge2$ and let $\Sigma^n\subset\mathbb R^{n+1}$ be a smooth closed embedded hypersurface diffeomorphic to $\mathbb S^n$. By the Jordan--Brouwer separation theorem it bounds a domain $\Omega$, and $\nu$ is the outward unit normal. Let $h$ be the second fundamental form with $\nu_i=h_i{}^kx_k$, let $\kappa_1\ge\dots\ge\kappa_n$ be the principal curvatures and $\sigma_k$ the $k$-th elementary symmetric function of $\kappa$, with $\sigma_0=1$. We assume that $\kappa(x)$ lies in the G\r{a}rding cone
\[
 \Gamma_{n-1}=\{\kappa\in\mathbb R^n:\ \sigma_1(\kappa)>0,\dots,\sigma_{n-1}(\kappa)>0\}
\]
at every $x\in\Sigma$. As in \Cref{sec:preliminaries}, this can only hold for the outward normal: at a point farthest from the origin all principal curvatures with respect to the outward normal are positive, so $\sigma_1<0$ there for the opposite normal. Write $\omega_n=|\mathbb S^n|$. A round sphere of radius $r$ has $\int\sigma_k\,dA=\binom nk\omega_nr^{n-k}$. Throughout this section
\[
 L=\Delta_{\mathbb S^n}+n,\qquad \mathcal E(\phi)=\int_{\mathbb S^n}\Bigl(\phi^2-\frac1n|D\phi|^2\Bigr)dz,
\]
which for $n=2$ are the operator and the energy of the previous sections. We use the same letters $\mathcal C$, $\mathcal G$, $u_c$, $F_t(z)$, $N^\pm$ as before.

\begin{theorem}\label{thm:higher}
Let $\Sigma^n\subset\mathbb R^{n+1}$, $n\ge2$, be a smooth closed embedded hypersurface diffeomorphic to $\mathbb S^n$ with $\kappa\in\Gamma_{n-1}$ on $\Sigma$. Then
\begin{equation}\label{eq:higher}
 \Bigl(\int_\Sigma\sigma_{n-1}\,dA\Bigr)^2\ \ge\ \frac{2n\,\omega_n}{n-1}\int_\Sigma\sigma_{n-2}\,dA ,
\end{equation}
with equality if and only if $\Sigma$ is a round sphere.
\end{theorem}

With the normalized quermassintegrals $\mathcal M_k:=\bigl(\binom nk\omega_n\bigr)^{-1}\int_\Sigma\sigma_k\,dA$, which equal $r^{n-k}$ on a sphere of radius $r$, \eqref{eq:higher} reads $\mathcal M_{n-1}^2\ge\mathcal M_{n-2}$. For $n=2$ we have $\Gamma_1=\{H>0\}$, $\sigma_1=H$ and $\frac{2n\omega_n}{n-1}=16\pi$, so \Cref{thm:higher} is \Cref{thm:spheres}.

\subsection{The cone \texorpdfstring{$\Gamma_{n-1}$}{Gamma(n-1)}}
\label{subsec:cone}

The following lemma replaces the inequality $\kappa_1\ge\frac12H>0$ of \Cref{sec:preliminaries}.

\begin{lemma}\label{lem:cone}
Let $\kappa\in\Gamma_{n-1}$ with $\kappa_1\ge\dots\ge\kappa_n$. Then $\kappa_{n-1}>0$, that is, at most one principal curvature is $\le0$. More precisely:
if $\sigma_n(\kappa)>0$, all $\kappa_i$ are positive; if $\sigma_n(\kappa)<0$, then $\kappa_n<0<\kappa_{n-1}$; and if $\sigma_n(\kappa)=0$, then $\kappa_n=0<\kappa_{n-1}$.
\end{lemma}

\begin{proof}
The polynomial $p(t)=\prod_{i=1}^n(t+\kappa_i)=\sum_{k=0}^n\sigma_k(\kappa)\,t^{n-k}$ has the roots $-\kappa_i$. Its coefficients $1,\sigma_1,\dots,\sigma_{n-1}$ are positive, so the coefficient sequence has at most one change of sign. By Descartes' rule of signs, $p$ has at most one positive root counted with multiplicity, so at most one $\kappa_i$ is negative.
If some $\kappa_a=0$, every term of $\sigma_{n-1}$ except $\prod_{i\ne a}\kappa_i$ contains $\kappa_a$, so $\prod_{i\ne a}\kappa_i=\sigma_{n-1}>0$. Since at most one factor is negative, none is, and none is zero; thus $\kappa_i>0$ for $i\ne a$. If no $\kappa_i$ vanishes, the sign of $\sigma_n$ is the parity of the number of negative $\kappa_i$, which is $0$ or $1$.
\end{proof}

Since the ordered principal curvatures are continuous and $\Sigma$ is compact, \Cref{lem:cone} gives
\begin{equation}\label{eq:c0}
 c_0:=\min_\Sigma\kappa_{n-1}>0 .
\end{equation}

\subsection{The Newton tensor and the divergence identity}
\label{subsec:newton}

Regard $h$ as an endomorphism of $T\Sigma$ and let $T_k=\sum_{j=0}^k(-1)^j\sigma_{k-j}h^j$ be the Newton tensors. We use the following facts~\cite{Reilly1973}. Each $T_k$ is symmetric and divergence-free, by the Codazzi equations. Moreover
\begin{equation}\label{eq:newton}
 \operatorname{tr}T_k=(n-k)\sigma_k,\qquad \operatorname{tr}(T_kh)=(k+1)\sigma_{k+1},\qquad T_{n-1}h=\sigma_n\,\mathrm{Id},
\end{equation}
the last by the Cayley--Hamilton theorem. In a principal frame, $T_{n-1}=\operatorname{diag}\bigl(\prod_{j\ne i}\kappa_j\bigr)$ is the cofactor matrix of $h$; for $n=2$ it is the tensor $C$ of \Cref{sec:preliminaries}. Put $T:=T_{n-1}$, so that
\[
 \nabla_iT^{ij}=0,\qquad T^{ij}g_{ij}=\sigma_{n-1},\qquad T^{ij}h_{ij}=n\sigma_n,\qquad T^{ij}h_i{}^k=\sigma_n g^{jk}.
\]

\begin{lemma}[Divergence identity in dimension $n$]\label{lem:divergence-n}
For $\phi\in C^\infty(\mathbb S^n)$ and $u=\langle x,\nu\rangle$,
\[
 \operatorname{div}_\Sigma\bigl(T[\phi(\nu)x^\top-u\,D\phi(\nu)]\bigr)=\sigma_{n-1}\,\phi(\nu)-u\,\sigma_n\,L\phi(\nu).
\]
\end{lemma}

\begin{proof}
The proof of \Cref{lem:divergence} uses only that $C$ is symmetric and divergence-free and the identities $C^{ij}g_{ij}=H$, $C^{ij}h_{ij}=2K$, $C^{ij}h_i{}^k=Kg^{jk}$, together with $g^{jk}D^2\phi(x_k,x_j)=\Delta_{\mathbb S^2}\phi$. Replace $C,H,K$ by $T,\sigma_{n-1},\sigma_n$ and $\mathbb S^2$ by $\mathbb S^n$. Then~\eqref{eq:div-1} becomes $T^{ij}\nabla_ix^\top_j=\sigma_{n-1}-n\,u\,\sigma_n$, the two terms $\sigma_n\langle D\phi(\nu),x^\top\rangle$ cancel as before, and the result is $\sigma_{n-1}\phi-nu\sigma_n\phi-u\sigma_n\Delta_{\mathbb S^n}\phi$.
\end{proof}

We also need the Minkowski formula of Hsiung~\cite{Hsiung1954} for the two top curvatures:
\begin{equation}\label{eq:hsiung}
 (n-1)\int_\Sigma\langle x,\nu\rangle\,\sigma_{n-1}\,dA=2\int_\Sigma\sigma_{n-2}\,dA .
\end{equation}
It follows by integrating $\operatorname{div}_\Sigma(T_{n-2}x^\top)=\operatorname{tr}T_{n-2}-u\operatorname{tr}(T_{n-2}h)=2\sigma_{n-2}-(n-1)u\sigma_{n-1}$, which uses $\nabla_ix^\top_j=g_{ij}-uh_{ij}$ and~\eqref{eq:newton}. For $n=2$ it is~\eqref{eq:minkowski-formulas}.

\subsection{The area measure and the signed support function}
\label{subsec:higher-measure}

The Gauss map $\nu:\Sigma\to\mathbb S^n$ has signed Jacobian $\det d\nu=\sigma_n$, where $\Sigma$ is oriented by $\nu$ and $\mathbb S^n$ by its outward normal. Its singular values form the compact null set $\mathcal C=\nu(\{\sigma_n=0\})$. Define
\[
 \mu=\nu_\#(\sigma_{n-1}\,dA),\qquad \widehat u(z)=\sum_{\nu(x)=z}\operatorname{sgn}\sigma_n(x)\,\langle x,z\rangle\quad(z\notin\mathcal C).
\]
Since $\sigma_{n-1}>0$, $\mu$ is a finite nonnegative measure with $\mu(\mathbb S^n)=\int_\Sigma\sigma_{n-1}\,dA$. For a smooth convex body with positive principal curvatures and support function $u$ one has $\nabla^2u+u\,g_{\mathbb S^n}=h^{-1}$, hence $Lu=\sum_i\kappa_i^{-1}=\sigma_{n-1}/\sigma_n$ and $\mu=Lu\,dz$.

\begin{lemma}\label{lem:mu-n}
$\widehat u\in L^1(\mathbb S^n)$, $\int_{\mathbb S^n}\widehat u\,\phi\,dz=\int_\Sigma u\,\sigma_n\,\phi(\nu)\,dA$ for $\phi\in C(\mathbb S^n)$, and $L\widehat u=\mu$ in $\mathcal D'(\mathbb S^n)$.
\end{lemma}

\begin{proof}
This is the proof of \Cref{lem:hat-u-area-formula,lem:mu-distributional}, with the Jacobian $\sigma_n$ in place of $K$ and \Cref{lem:divergence-n} in place of \Cref{lem:divergence}.
\end{proof}

\subsection{Growth of \texorpdfstring{$\mu$}{mu} and regularity of \texorpdfstring{$\widehat u$}{u-hat}}
\label{subsec:higher-growth}

In dimension two one positive principal curvature gave $\mu(B_r)=O(r)$. Here the $n-1$ uniformly positive principal curvatures of~\eqref{eq:c0} give $\mu(B_r)=O(r^{n-1})$. The potential theory on $\mathbb S^n$ only needs a growth exponent larger than $n-2$, the exponent of the Green function.

\begin{lemma}[Growth of $\mu$]\label{lem:growth-n}
There is a constant $C$, depending on $\Sigma$, such that $\mu(B_r(z))\le C\,r^{n-1}$ for all $z\in\mathbb S^n$ and $0<r\le1$, where $B_r(z)$ is the geodesic ball.
\end{lemma}

\begin{proof}
Fix $p_0\in\Sigma$. Let $e_1,\dots,e_n$ be an orthonormal principal frame at $p_0$ with $h(e_a)=\kappa_ae_a$; by~\eqref{eq:c0}, $\kappa_a\ge c_0$ for $a\le n-1$. Regard the $e_a$ as fixed vectors of $\mathbb R^{n+1}$, and choose coordinates $y=(s,t)\in\mathbb R^{n-1}\times\mathbb R$ near $p_0=0$ with $\partial_{s_a}=e_a$ ($a\le n-1$) and $\partial_t=e_n$ at $p_0$. Put
\[
 g(p)=\bigl(\langle\nu(p),e_1\rangle,\dots,\langle\nu(p),e_{n-1}\rangle\bigr)\in\mathbb R^{n-1}.
\]
At $p_0$ the matrix $\partial_sg=\bigl(\langle d\nu(e_b),e_a\rangle\bigr)_{a,b\le n-1}$ is $\operatorname{diag}(\kappa_1,\dots,\kappa_{n-1})\ge c_0\,\mathrm{Id}$. By continuity there are $\delta>0$ and $\Lambda$ such that on $Q=[-\delta,\delta]^n$ the symmetric part of $\partial_sg$ is at least $\frac{c_0}2\mathrm{Id}$, $dA\le\Lambda\,dy$, and $\sigma_{n-1}\le\Lambda$. For fixed $t$ and $s,s'\in[-\delta,\delta]^{n-1}$, integrating along the segment from $s'$ to $s$ gives
\[
 \langle g(s,t)-g(s',t),\,s-s'\rangle\ge\tfrac{c_0}2|s-s'|^2,\qquad\text{hence}\qquad |g(s,t)-g(s',t)|\ge\tfrac{c_0}2|s-s'| .
\]
If $\nu(p)\in B_r(z)$, then $|g(p)-(\langle z,e_a\rangle)_a|\le|\nu(p)-z|<r$. So for fixed $t$ the set $A_t$ of those $s$ with $\nu(s,t)\in B_r(z)$ has diameter at most $4r/c_0$, and its $(n-1)$-dimensional measure is at most $|B^{n-1}|(4r/c_0)^{n-1}$. By Fubini,
\[
 \int_{\nu^{-1}(B_r(z))\cap Q}\sigma_{n-1}\,dA\le\Lambda^2\cdot2\delta\cdot|B^{n-1}|\Bigl(\frac{4}{c_0}\Bigr)^{n-1}r^{n-1}=:C_{p_0}r^{n-1},
\]
with $C_{p_0}$ independent of $z$ and $r$. Cover $\Sigma$ by finitely many such boxes, as in the proof of \Cref{lem:linear-growth}.
\end{proof}

\begin{lemma}[Regularity in dimension $n$]\label{lem:regularity-n}
$\mu\in H^{-1}(\mathbb S^n)$ and $\mu$ acts nonnegatively on nonnegative functions of $H^1(\mathbb S^n)$. The function $\widehat u$ has a representative in $C^0(\mathbb S^n)\cap H^1(\mathbb S^n)$, which is smooth on $\mathbb S^n\setminus\mathcal C$ and agrees there with the pointwise sum, and
\[
 n\int_{\mathbb S^n}\widehat u\,dz=\int_\Sigma\sigma_{n-1}\,dA,\qquad n\,\mathcal E(\widehat u)=\int_{\mathbb S^n}\widehat u\,d\mu .
\]
\end{lemma}

\begin{proof}
We go through \Cref{subsec:regularity} and list the changes.

\emph{Mollifier.} \Cref{lem:mollifier} holds on $\mathbb S^n$ with the same proof. Replace $4\pi$ by $\omega_n$, the radial Laplacian by $\Phi''+(n-1)\cot d\,\Phi'$, and the eigenvalues by $\lambda=\ell(\ell+n-1)$, whose eigenspaces are the spherical harmonics of degree $\ell$~\cite{AtkinsonHan2012}; \eqref{eq:H1-spectral} is unchanged.

\emph{The potential $w_\mu$.} For $n\ge3$ the Green function of the Laplacian satisfies $|G_0(\omega,\zeta)|\le C\,d(\omega,\zeta)^{2-n}$~\cite[Chap.~4, Thm.~4.13]{Aubin1998}. The logarithmic estimate in the proof of \Cref{lem:dual} is replaced by the following. For $0<r\le1$, by Fubini and \Cref{lem:growth-n},
\[
 \int_{B_r(\omega)}d^{\,2-n}\,d\mu=r^{2-n}\mu(B_r(\omega))+(n-2)\int_0^rs^{1-n}\mu(B_s(\omega))\,ds\le(n-1)\,C\,r ,
\]
uniformly in $\omega$. With $c_\mu=\mu(\mathbb S^n)/\omega_n$ the rest of the proof of \Cref{lem:dual} is unchanged and gives $w_\mu\in C^0\cap H^1$, $-\Delta w_\mu=\mu-c_\mu$, $\mu\in H^{-1}$, and the positivity of $\mu$.

\emph{Regularity.} Let $\varphi=\widehat u+w_\mu$. By \Cref{lem:mu-n}, $L\varphi=c_\mu+n\,w_\mu=:f\in C^0$. Testing with spherical harmonics (as in the proof of \Cref{lem:regularity}) gives $\varphi_j=f_j/(n-\lambda_j)$ for $\lambda_j\ne n$, while the component in the eigenspace $\lambda=n$ (the linear functions) is smooth. Since $|n-\lambda_j|\ge(\lambda_j+1)/2$ for $\lambda_j\in\{0\}\cup[2n+2,\infty)$, we get $\varphi\in H^2(\mathbb S^n)$.
For $n\ge4$ the embedding $H^2\subset C^0$ fails, so we argue in charts. There $\varphi\in W^{2,2}_{\rm loc}$ is a strong solution of an elliptic equation with smooth coefficients and continuous right-hand side $f$, so $\varphi\in W^{2,p}_{\rm loc}$ for every $2\le p<\infty$~\cite[Lemma~9.16]{GT}. Hence $\varphi$ is continuous, by the Sobolev embedding with $p>n/2$~\cite[Thm.~7.26]{GT}. Therefore $\widehat u=\varphi-w_\mu$ has a representative in $C^0\cap H^1$. The smoothness on $\mathbb S^n\setminus\mathcal C$ and the agreement with the pointwise sum follow as in \Cref{lem:regularity}.

\emph{Identities.} Testing $L\widehat u=\mu$ with $\phi\equiv1$, $L1=n$, gives the mass identity. Testing with $T_\varepsilon\widehat u$ and letting $\varepsilon\to0$ as in \Cref{lem:regularity} gives $\int\widehat u\,d\mu=n\int\widehat u^2\,dz-\int|D\widehat u|^2\,dz=n\,\mathcal E(\widehat u)$.
\end{proof}

\begin{lemma}[Spectral inequality on $\mathbb S^n$]\label{lem:E-inequality-n}
For every $V\in H^1(\mathbb S^n)$,
\[
 \mathcal E(V)\le\frac1{\omega_n}\Bigl(\int_{\mathbb S^n}V\,dz\Bigr)^2,
\]
with equality if and only if $V=c+\langle a,z\rangle$ for some $c\in\mathbb R$, $a\in\mathbb R^{n+1}$.
\end{lemma}

\begin{proof}
By~\eqref{eq:H1-spectral}, $\mathcal E(V)=\sum_\ell\bigl(1-\frac{\ell(\ell+n-1)}n\bigr)\|V_\ell\|_{L^2}^2$, with $V_\ell$ the component of degree $\ell$. The coefficient is $1$ for $\ell=0$, $0$ for $\ell=1$ (whose eigenspace consists of the linear functions), and at most $1-\frac{2(n+1)}n<0$ for $\ell\ge2$. Conclude as in \Cref{lem:E-inequality}.
\end{proof}

\subsection{The height filtration}
\label{subsec:higher-topology}

\begin{lemma}\label{lem:attach-n}
\Cref{lem:attach-cell} holds for $\Sigma^n$ with $K$ replaced by $\sigma_n$: at an active point with $\sigma_n>0$ a $0$-cell is attached, at an active point with $\sigma_n<0$ a $1$-cell is attached, and inactive points do not change the homotopy type. The set $\mathcal N=\mathcal C\cup(-\mathcal C)\cup\mathcal T$ of non-generic directions is a null set of $\mathbb S^n$.
\end{lemma}

\begin{proof}
The boundary Morse theory of~\cite{Hajduk1981} holds in every dimension. At an active point the Hessian of $f_z|_\Sigma$ is $h$, by the same computation as in \Cref{lem:attach-cell}. Its index is the number of negative principal curvatures, which by \Cref{lem:cone} is $0$ if $\sigma_n>0$ and $1$ if $\sigma_n<0$.
At active and inactive points the Hessian is $\pm h$, with determinant $\pm\sigma_n\ne0$ for $z\notin\mathcal C\cup(-\mathcal C)$. The argument for the set $\mathcal T$ of ties is unchanged: $\nabla_{\mathbb S^n}(u_i-u_j)=p_i-p_j\ne0$ on $\{u_i=u_j\}$, so each such set is a smooth hypersurface of $\mathbb S^n$, hence null.
\end{proof}

The proof of \Cref{lem:no-loops} used the Gauss--Bonnet theorem. In dimension $n$ we use Lefschetz duality instead; this also gives a second proof for $n=2$.

\begin{lemma}\label{lem:no-loops-n}
For $z\in\mathcal G$ every saddle of $z$ is merging, and $N^+(t)-N^-(t)=\beta_0(F_t(z))$ for every regular $t$.
\end{lemma}

\begin{proof}
\Cref{lem:components} holds verbatim. Fix $T_0<\min_{x\in\overline\Omega}\langle x,z\rangle$. We first compute $\beta_1$ of $F_t(z)$ (homology with $\mathbb Q$ coefficients). Attaching a $1$-cell $e$ to a space $X$ gives the exact sequence
$H_1(X)\to H_1(X\cup e)\to H_1(X\cup e,X)\cong\mathbb Q\xrightarrow{\ \partial\ }H_0(X)$, where $\partial$ sends the generator to the difference of the classes of the two endpoints of $e$, and $H_2(X\cup e,X)=0$, so that the first map is injective.
Thus $\beta_1$ increases by one if both endpoints lie in the same component ($\partial=0$), and does not change if $e$ joins two components ($\partial\ne0$). By \Cref{lem:attach-n}, $\beta_1(F_t(z))=N^-_{\rm loop}(t)$ for every regular $t$; in particular $N^-_{\rm loop}=\beta_1(\overline\Omega)$, since $F_{T_0}(z)=\overline\Omega$.

By \Cref{lem:attach-n}, $\overline\Omega$ is homotopy equivalent to a CW complex of dimension at most $1$, so $H^n(\overline\Omega;\mathbb Q)=0$ since $n\ge2$. The compact domain $\overline\Omega\subset\mathbb R^{n+1}$ is an oriented manifold with boundary $\Sigma$, so Lefschetz duality~\cite[Thm.~3.43]{Hatcher2002} gives $H_1(\overline\Omega,\Sigma;\mathbb Q)\cong H^n(\overline\Omega;\mathbb Q)=0$. In the exact sequence $H_1(\Sigma;\mathbb Q)\to H_1(\overline\Omega;\mathbb Q)\to H_1(\overline\Omega,\Sigma;\mathbb Q)=0$ the first group vanishes because $\Sigma\cong\mathbb S^n$ and $n\ge2$. Hence $\beta_1(\overline\Omega)=0$, that is, $N^-_{\rm loop}=0$. As in the proof of \Cref{lem:no-loops}, $N^-_{\rm loop}(t)\le N^-_{\rm loop}(T_0)=0$ for every $t$, and \Cref{lem:components} gives $\beta_0(F_t(z))=N^+(t)-N^-(t)$, with $N^+-N^-=\beta_0(\overline\Omega)=1$ at $t=T_0$.
\end{proof}

The proofs of \Cref{prop:uhat-sphere,prop:comparison} use only \Cref{lem:components,lem:no-loops}, the continuity of $\widehat u$, and the Lipschitz continuity of $u_c$. With \Cref{lem:no-loops-n,lem:regularity-n} in their place they give, for every $z\in\mathcal G$,
\begin{equation}\label{eq:comparison-n}
 \widehat u(z)-u_c(z)=\int_{T_0}^{u_c(z)}\bigl(\beta_0(F_t(z))-1\bigr)\,dt\ \ge\ 0,\qquad\text{hence}\qquad \widehat u\ge u_c\ \text{ on }\mathbb S^n .
\end{equation}

\subsection{Proof of \texorpdfstring{\Cref{thm:higher}}{the higher-dimensional theorem}}
\label{subsec:higher-proof}

Let $A=\int_\Sigma\sigma_{n-1}\,dA=\mu(\mathbb S^n)$ and $u=\langle x,\nu\rangle$. By~\eqref{eq:hsiung}, $u\le u_c(\nu)$ and $\sigma_{n-1}>0$, then~\eqref{eq:comparison-n} and $\mu\ge0$, and finally \Cref{lem:regularity-n,lem:E-inequality-n} with $\int\widehat u\,dz=A/n$:
\begin{equation}\label{eq:chain-n}
\begin{aligned} \frac2{n-1}\int_\Sigma\sigma_{n-2}\,dA&=\int_\Sigma u\,\sigma_{n-1}\,dA\le\int_{\mathbb S^n}u_c\,d\mu\\&\le\int_{\mathbb S^n}\widehat u\,d\mu=n\,\mathcal E(\widehat u)\le\frac n{\omega_n}\Bigl(\int\widehat u\,dz\Bigr)^2=\frac{A^2}{n\,\omega_n}.\end{aligned}
\end{equation}
This is~\eqref{eq:higher}.

\emph{Equality.} Suppose equality holds in~\eqref{eq:higher}. Then every inequality in~\eqref{eq:chain-n} is an equality. By \Cref{lem:E-inequality-n}, $\widehat u=c+\langle a,z\rangle$ with $c=A/(n\omega_n)>0$. Hence $\mu=L\widehat u=nc\,dz$, and $\int(\widehat u-u_c)\,d\mu=nc\int(\widehat u-u_c)\,dz=0$ together with $\widehat u-u_c\ge0$ continuous gives $\widehat u=u_c$. So $\hull\overline\Omega=\overline B_c(a)$.
Equality in the first inequality of~\eqref{eq:chain-n}, a nonnegative continuous integrand and $\sigma_{n-1}>0$ give $\langle x-a,\nu(x)\rangle=c$ on $\Sigma$. Since $|x-a|\le c$, the Cauchy--Schwarz inequality forces $x-a=c\,\nu(x)$, so $\Sigma\subset\partial B_c(a)$, and $\Sigma=\partial B_c(a)$ by invariance of domain as in the proof of \Cref{thm:spheres}.
Conversely, a sphere of radius $r$ has $\int\sigma_{n-1}=n\omega_nr$ and $\int\sigma_{n-2}=\binom n2\omega_nr^2$, and~\eqref{eq:higher} is an equality. \qed

\begin{remark}[Where $(n-1)$-convexity is used]\label{rem:higher-use}
The hypothesis $\kappa\in\Gamma_{n-1}$ enters at four places:
\begin{itemize}
\item through $\sigma_{n-1}>0$, in the first inequality of~\eqref{eq:chain-n} and in the positivity of $\mu$;
\item through the bound~\eqref{eq:c0} on $n-1$ principal curvatures, in the growth exponent $n-1>n-2$ needed for the potential theory;
\item through \Cref{lem:cone}, which allows at most one negative principal curvature, so that the height filtration attaches only cells of dimension $0$ and $1$;
\item to fix the orientation.
\end{itemize}
For $n\ge3$, mean convexity alone gives neither the second nor the third: cells of every dimension up to $n-1$ can then occur. The sphere hypothesis enters only through $H_1(\Sigma;\mathbb Q)=0$ in \Cref{lem:no-loops-n}.
\end{remark}

\begin{remark}[Scope]\label{rem:higher-scope}
For $n=2$ the Minkowski formula~\eqref{eq:minkowski-formulas} links the measure $\mu=\nu_\#(H\,dA)$ with the area, and \Cref{thm:spheres} is the full Minkowski inequality. For $n\ge3$, formula~\eqref{eq:hsiung} links $\nu_\#(\sigma_{n-1}dA)$ with $\int\sigma_{n-2}$, and the argument yields only the inequality between the two top quermassintegrals.
The other inequalities of the family, for instance between $\int\sigma_{n-1}$ and $|\Sigma|$, involve the area measures $\nu_\#(\sigma_k\,dA)$ with $k<n-1$. For smooth convex bodies with positive principal curvatures their densities are nonlinear functions of the Hessian of the support function, so they are not reached by the linear equation $L\widehat u=\mu$.
\end{remark}

\end{document}